\documentclass[a4paper, 11pt, oneside]{amsart}

\title{Complete asymptotics of the K\"ahler-Ricci flow on K-semistable Fano manifolds}
\date{\today}
\author{Shing Tak Lam}
\address{Mathematics Institute, University of Warwick, Coventry CV4 7AL, United Kingdom}
\email{Shing-Tak.Lam@warwick.ac.uk}

\usepackage[margin=1in]{geometry}

\usepackage[UKenglish]{babel}
\usepackage{csquotes}

\usepackage[
    style=alphabetic, 
    isbn=false, 
    doi=false,
    url=false,
    eprint=false,
    maxalphanames=5,
    maxbibnames=10]{biblatex}
\usepackage[ocgcolorlinks, linkcolor=blue, citecolor=cyan]{hyperref}

\usepackage{tikz-cd}

\usepackage{amssymb}
\usepackage{physics}
\usepackage{mathtools}
\usepackage{enumerate}
\usepackage[shortlabels]{enumitem}
\usepackage{caption}
\usepackage{hypcap}

\newcommand{\Z}{\mathbb Z}
\newcommand{\Q}{\mathbb Q}
\newcommand{\R}{\mathbb R}
\newcommand{\C}{\mathbb C}
\renewcommand{\P}{\mathbb P}

\renewcommand{\epsilon}{\varepsilon}

\DeclareMathOperator{\Ad}{Ad}
\DeclareMathOperator{\pr}{pr}
\DeclareMathOperator{\SL}{SL}
\DeclareMathOperator{\PSL}{PSL}
\DeclareMathOperator{\PSU}{PSU}
\DeclareMathOperator{\Aut}{Aut}
\DeclareMathOperator{\id}{id}
\DeclareMathOperator{\Lie}{Lie}
\DeclareMathOperator{\Ham}{Ham}
\DeclareMathOperator{\Symp}{Symp}
\DeclareMathOperator{\Gr}{Gr}

\DeclareMathOperator{\Ric}{Ric}
\DeclareMathOperator{\Rm}{Rm}

\DeclareMathOperator{\Sym}{Sym}
\DeclareMathOperator{\LGr}{LGr}

\newcommand{\mfg}{\mathfrak g}
\newcommand{\mfm}{\mathfrak m}

\newcommand{\mcC}{\mathcal C}
\newcommand{\mcD}{\mathcal D}
\newcommand{\mcG}{\mathcal G}
\newcommand{\mcH}{\mathcal H}
\newcommand{\mcJ}{\mathcal J}
\newcommand{\mcL}{\mathcal L}
\newcommand{\mcM}{\mathcal M}
\newcommand{\mcN}{\mathcal N}
\newcommand{\mcR}{\mathcal R}
\newcommand{\mcU}{\mathcal U}

\newcommand{\mcJint}{\mathcal J_{\mathrm{int}}}
\newcommand{\Don}{\mathrm{Don}}

\newcommand{\del}{\partial}
\newcommand{\delbar}{\overline{\partial}}

\newcommand{\llangle}{\langle\!\langle}
\newcommand{\rrangle}{\rangle\!\rangle}

\usepackage{amsthm}
\usepackage[noabbrev]{cleveref}

\newtheorem{theorem}{Theorem}[section]
\newtheorem{proposition}[theorem]{Proposition}
\newtheorem{lemma}[theorem]{Lemma}
\newtheorem{corollary}[theorem]{Corollary}

\theoremstyle{definition}

\newtheorem{remark}[theorem]{Remark}

\begin{document}

\begin{abstract}
    We prove that the asymptotics of the K\"ahler-Ricci flow on a K-semistable Fano manifold with smooth K-polystable degeneration are determined by a sequence of test configurations, induced from the iterated balancing filtration of Haiden-Katzarkov-Kontsevich-Pandit and Ib\'a\~nez N\'u\~nez. This proves an algebro-geometric refinement of a conjecture of La Nave-Tian in this setting.

    We prove the analogous result for the inverse Monge-Amp\`ere flow, introduced by Collins-Hisamoto-Takahashi, using the moment map interpretation of the Ding functional due to Donaldson. The result for the K\"ahler-Ricci flow follows from a comparison between the two flows on K-semistable Fano manifolds, using Perelman's estimates for the K\"ahler-Ricci flow and an inequality due to Donaldson relating the Ding functional and the \(H\)-functional.

    As an application, we describe the asymptotics of the K\"ahler-Ricci flow on certain deformations of the Mukai-Umemura threefold studied by Tian.

\end{abstract}

\maketitle

\section{Introduction}

Let \(X\) be a Fano manifold. A fundamental problem in K\"ahler geometry is to characterise the existence of K\"ahler-Einstein metrics on \(X\). The Yau-Tian-Donaldson conjecture, proven by Chen-Donaldson-Sun \cite{chenKahlerEinsteinMetricsFano2015,chenKahlerEinsteinMetricsFano2015a,chenKahlerEinsteinMetricsFano2015b}, states that the existence of a K\"ahler-Einstein metric is equivalent to the K-polystability of \((X, -K_X)\). One key question is then to understand the degeneration of a K-semistable Fano manifold to a K-polystable Fano variety. Motivated by this question, we will give a complete description of the asymptotics of the K\"ahler-Ricci flow on K-semistable Fano manifolds, in terms of the underlying algebraic geometry. Our main result implies that the K\"ahler-Ricci flow determines a sequence of test configurations, taking a K-semistable Fano to its K-polystable degeneration, provided the latter is smooth.

In \cite{hamiltonThreemanifoldsPositiveRicci1982}, Hamilton introduced the \emph{Ricci flow}, as a method to produce Einstein metrics. The Ricci flow preserves the K\"ahler condition, and was first studied by Cao \cite{caoDeformationKahlerMetrics1985}, who proved that on a Fano manifold, the \emph{K\"ahler-Ricci flow} for \(\omega(t) \in 2\pi c_1(X)\)
\[\pdv{\omega}{t} = -\Ric(\omega) + \omega\]
exists for all time. The K\"ahler-Ricci flow was used by Chen-Sun-Wang \cite{chenSpaceRicciFlows2020,chenKahlerRicciFlowKahlerEinstein2018} to give a proof of the Yau-Tian-Donaldson conjecture for Fano manifolds.

Fixing a K\"ahler metric \(\omega_0 \in 2\pi c_1(X)\), any other K\"ahler metric \(\omega \in 2\pi c_1(X)\) is of the form
\[\omega_\phi = \omega_0 + i\del\delbar\phi,\]
for some \(\phi \in C^\infty(X, \R)\). We let
\[\mcH = \{\phi \in C^\infty(X, \R) \mid \omega_\phi > 0\}\]
denote the space of \emph{K\"ahler potentials}. We define the \emph{Ricci potential} \(\rho_\phi\) as the unique function satisfying
\[\Ric(\omega_\phi) - \omega_\phi = i\del\delbar \rho_\phi \qqtext{and} \frac{1}{V}\int_X e^{\rho_\phi}\omega_\phi^n = 1,\]
where \(V = \int_X\omega^n\) is a topological constant. As such, the K\"ahler-Ricci flow may be written as a scalar equation
\[\pdv{\phi}{t} = -\rho_\phi.\]

If \(X\) admits a K\"ahler-Einstein metric, then the K\"ahler-Ricci flow converges \cite{tianConvergenceKahlerRicciFlow2007,tianPerelmansEntropyKahlerRicci2013,tianConvergenceKahlerRicciFlow2013,collinsTwistedKahlerRicciFlow2016,dervanKahlerRicciFlowOptimal2020}. Similarly, if the K\"ahler-Ricci flow path has finite length, with respect to a suitable metric, then it converges to a K\"ahler-Einstein metric \cite{clarkeRicciFlowMetric2013,mcferonMabuchiMetricKahlerRicci2014,darvasGeodesicRaysKahlerRicci2017}. Thus, it remains to understand the asymptotics of the K\"ahler-Ricci flow when it diverges.

A conjecture of La Nave-Tian \cite{lanaveSolitontypeMetricsKahlerRicci2016} states that a divergent K\"ahler-Ricci flow trajectory should be asymptotic to a geodesic ray, see for instance \cite[Conjecture 4.10]{rubinsteinSmoothSingularKahlerEinstein2014}. In \cite[Theorem 2]{darvasGeodesicRaysKahlerRicci2017}, Darvas-He proved that any diverging K\"ahler-Ricci flow trajectory is (\(d_p\)-weakly) asymptotic to a geodesic ray. We are interested in the algebraic geometry related to La Nave-Tian's conjecture.

Let \((X, J)\) be a K-semistable Fano manifold, with \(\omega \in 2\pi c_1(X, J)\). We let \(\phi(t)\) denote the K\"ahler-Ricci flow on \((X, J, \omega)\). In \cite{chenSpaceRicciFlows2020} and \cite{chenKahlerRicciFlowKahlerEinstein2018}, Chen-Wang and Chen-Sun-Wang proved that the K\"ahler-Ricci flow converges to a \(\Q\)-Fano variety \(X_\infty\), with a weak K\"ahler-Einstein metric \(\omega_\infty\). We will assume that \(X_\infty\) is in fact smooth, and we may assume that \(X_\infty = (X, J_\infty)\) for some complex structure \(J_\infty\), and \(X_\infty\) admits a smooth K\"ahler-Einstein metric \(\omega_\infty\).

We let \(G_\infty\) denote the group of Hamiltonian isometries of \((X_\infty, \omega_\infty)\), with Lie algebra \(\mfg_\infty\). This is a finite-dimensional compact Lie group. Let \(G_\infty^\C\) the complexification of \(G_\infty\). For a K\"ahler structure \((J', \omega')\) on \(X\), we let \(\mcH_{J', \omega'}\) denote the space of K\"ahler potentials of \((X, J', \omega')\). For \(J'\) sufficiently close to \(J_\infty\) and compatible with \(\omega_\infty\), Chen-Sun constructs a locally isometric embedding \(F \colon W \to \mcH_{J', \omega_\infty}\), where \(W \subseteq G^\C_\infty/G_\infty\) is an open subset \cite[436]{chenCalabiFlowGeodesic2014}. We let \(d\) denote the Mabuchi distance on \(\mcH_{J', \omega_\infty}\).

The main result of this paper is the following.

\begin{theorem}
    \label{thm:intro-krf}
    There exist a time \(T > 0\), a symplectomorphism \(f \colon (X, \omega(T)) \to (X, \omega_\infty)\), \(\xi_1, \dots, \xi_k \in \mfg_\infty\) and a constant \(C > 0\), such that if we let \(J_T = (f^{-1})^*J\), and let \(F\) denote the embedding into \(\mcH_{J_T, \omega_\infty}\) of an open neighbourhood of \(G_\infty^\C/G_\infty\), then
    \[d\left(\phi(t), \phi(T) + f^*F(\exp(i\log(t)\xi_1 + i\log\log(t)\xi_2 + \cdots + i\log\cdots \log(t)\xi_k))\right) < C\]
    for all \(t\) sufficiently large.
\end{theorem}

This gives a complete description of the asymptotics of the K\"ahler-Ricci flow in terms of algebraic geometry, as \(\xi_1\) in fact corresponds to a test configuration of \((X, J)\), with central fibre \(X_\infty\), up to biholomorphism. The \(\xi_2, \dots, \xi_k\) correspond to product test configurations of \(X_\infty\). This sequence of test configurations is independent of the choice of initial metric \(\omega\), and hence the K\"ahler-Ricci flow determines a canonical sequence of test configurations, taking a K-semistable Fano manifold to its K-polystable degeneration, provided the latter is smooth.

In addition, \Cref{thm:intro-krf} implies that \(\phi(t)\) is asymptotic to the geodesic ray given by \(f^*F(\exp(it\xi_1))\), both in the sense of Chen-Sun \cite{chenCalabiFlowGeodesic2014} and Darvas-He \cite{darvasGeodesicRaysKahlerRicci2017}.

As part of their programme on categorical K\"ahler geometry \cite{haidenCategoricalKahlerGeometry2026}, Haiden-Katzarkov-Kontsevich-Pandit define the iterated balancing filtration for an object in an abelian category \cite{haidenSemistabilityModularLattices2023}. This was generalised to good moduli stacks by Ib\'a\~nez N\'u\~nez \cite{ibaneznunezRefinedHarderNarasimhanFiltrations2024}. They conjectured that the asymptotics of geometric flows are determined by algebraic geometry, via the iterated balancing filtration. Haiden-Katzarkov-Kontsevich-Pandit proved this conjecture for quiver representations \cite{haidenSemistabilityModularLattices2023} and holomorphic vector bundles on curves \cite{haidenIteratedLogarithmsGradient2018}. Building on this work, the author proved in \cite{lamSemistabilityAsymptoticsGeometric2026} an analogous result for the Calabi flow and the Yang-Mills flow over general smooth projective varieties. \Cref{thm:intro-krf} proves the analogue of their conjecture for the K\"ahler-Ricci flow.

One key difference with \cite{lamSemistabilityAsymptoticsGeometric2026} is that the K\"ahler-Ricci flow is \emph{not} a moment map flow. As such, the techniques used in \cite{lamSemistabilityAsymptoticsGeometric2026} do not apply directly to the K\"ahler-Ricci flow. We thus take a different approach, motivated by the moment map geometry of the K\"ahler-Einstein equation, which we now recall. In \cite{donaldsonDingFunctionalBerndtsson2017}, Donaldson proved that for an appropriate choice of K\"ahler structure on the space of integrable complex structures, the moment map is given by
\[\mu(J) = \frac{1}{V}(e^{\rho_J} - 1).\]
The associated Kempf-Ness functional is the \emph{Ding functional} \(\mcD\). We recall that the Ding functional \(\mcD \colon \mcH \to \R\) is defined variationally via
\[\delta D(\varphi) = \frac{1}{V}\int_X(\delta\varphi)(e^{\rho_\varphi} - 1)\omega_\varphi^n.\]
Integerating along a path from a reference metric, we obtain the formula
\[\mcD(\varphi) = -\log(\int_Xe^{-\varphi + \rho_0}\omega_0^n) - E(\varphi),\]
where \(E\) is the Aubin-Yau functional, defined by the variational formula
\[\delta E(\varphi) = \frac{1}{V}\int_X\delta\varphi\omega_\varphi^n.\]

The gradient flow of the Ding functional is the \emph{inverse Monge-Amp\`ere flow}, introduced by Collins-Hisamoto-Takahashi \cite{collinsInverseMongeAmpereFlow2022}, which is given by
\[\pdv{\psi}{t} = 1 - e^{\rho_\psi}.\]
In particular, the inverse Monge-Amp\`ere flow is closer to the setting of our prior work, and the first step in the proof of \Cref{thm:intro-krf} is to establish the asymptotic behaviour of the inverse Monge-Amp\`ere flow.

In \cite[Theorem 1.3]{collinsInverseMongeAmpereFlow2022}, Collins-Hisamoto-Takahashi prove that the inverse Monge-Amp\`ere flow exists for all time. The long-time asymptotics of the flow have been studied by Xia \cite{xiaSharpLowerBounds2021}, Hisamoto \cite{hisamotoGeometricFlowMultiplier2023} and Klemyatin \cite{klemyatinConvergenceInverseMongeAmpere2025}, who showed that the flow is asymptotic to a geodesic ray, analogous to the result of Darvas-He \cite{darvasGeodesicRaysKahlerRicci2017} for the K\"ahler-Ricci flow.

One may consider the inverse Monge-Amp\`ere flow as a flow on complex structures \(J(t)\) instead. The next result is a stability result for the inverse Monge-Amp\`ere flow, analogous to the results of Chen-Sun \cite[Theorem 5.3]{chenCalabiFlowGeodesic2014} on the Calabi flow and Sun-Wang \cite{sunKahlerRicciFlowKahlerEinstein2015} on the K\"ahler-Ricci flow.

\begin{theorem}
    [{\Cref{thm:inv-ma-flow-stability}}] 
    \label{thm:intro-inv-ma-stability}
    Suppose \((X, J_0, \omega)\) is a K\"ahler-Einstein Fano manifold. Then there exists \(k \gg 0\), and a \(C^{k+10, \alpha}\)-neighbourhood \(\mcU\) of \(J_0\) in \(\mcJint\), such that for any \(J \in \mcU\), the inverse Monge-Amp\`ere flow \(J(t)\) with \(J(0) = J\) converges polynomially fast to a K\"ahler-Einstein complex structure \(J_\infty\) in the \(C^{k, \alpha}\)-topology. Up to a Hamiltonian diffeomorphism, we may assume that \(J_\infty\) is smooth, and that the convergence is in the smooth topology.
\end{theorem}

This result allows us to state the following theorem, which relates the asymptotics of the inverse Monge-Amp\`ere flow on a small deformation of a K\"ahler-Einstein Fano manifold to the iterated balancing filtration. Let us assume that \(J_\infty\) is smooth, and write \(X_\infty = (X, J_\infty)\). Let \(G_\infty\) denote the group of Hamiltonian isometries of \((X_\infty, \omega)\). The space \(H^1(X_\infty, T^{1, 0}X_\infty)\) parametrises first order deformations of \(X_\infty\), and admits a linear action of \(G_\infty^\C\).

\begin{theorem}
    [\Cref{thm:inv-ma-flow-asymptotics}] 
    \label{thm:intro-inv-ma}
    There exist \(\xi_1, \dots, \xi_k \in \mfg_\infty\), such that if \(\psi(t)\) is the inverse Monge-Amp\`ere flow on \((X, J, \omega)\), then there exists a constant \(C > 0\) such that
    \[d(\psi(t), F(\exp(i\log(t)\xi_1 + i\log\log(t)\xi_2 + \cdots + i\log\cdots\log(t)\xi_k))) < C\]
    for all \(t\). Moreover, the \(\xi_i\) are determined by the iterated balancing filtration for the point \(v \in [H^1(X_\infty, T^{1, 0}X_\infty)/G_\infty^\C]\) corresponding to \((X, J)\). The term \(\xi_1\) corresponds to a test configuration of \((X, J)\), with central fibre \(X_\infty\), and \(\xi_2, \dots, \xi_k\) correspond to product test configurations of \(X_\infty\).
\end{theorem}

We will now explain the relationship between the K\"ahler-Ricci flow and the iterated balancing filtration. In our setting, the K\"ahler-Ricci flow, as a flow on complex structures, converges to a K\"ahler-Einstein complex structure \(J_\infty'\). By Chen-Sun \cite[Theorem 1.3]{chenCalabiFlowGeodesic2014}, there exists a symplectomorphism \(f \in \Symp(X, \omega)\), such that \(f^*J_\infty' = J_\infty\). Writing \(X_\infty' = (X, J_\infty')\) and letting \(G_\infty'\) denote the group of Hamiltonian isometries of \((X_\infty', \omega)\), we thus obtain that the \(\xi_i\) are determined by the iterated balancing filtration of some \(v' \in [H^1(X_\infty', T^{1,0}X_\infty')/ (G_\infty')^\C]\), up to pullback by \(f\). Thus, up to a symplectomorphism, the asymptotics of the K\"ahler-Ricci flow agree with the asymptotics of the inverse Monge-Amp\`ere flow, which are determined by the iterated balancing filtration.

\begin{remark}
    \label{rem:moduli}
    We will now explain the relationship between the \(\xi_i\) and moduli theory. Recently, it has been shown that there exists an algebraic stack \(\mcM^{\mathrm K}_{n, V}\) parametrising families of K-semistable Fano varieties with dimension \(n\) and volume \(V\), and that \(\mcM^{\mathrm K}_{n, V}\) admits a good moduli space \(M^{\mathrm K}_{n, V}\) \cite{alperReductivityAutomorphismGroup2020,blumPropernessKmoduliSpaces2021,blumOpennessKsemistabilityFano2022}. We refer to \cite[Chapters 7 and 8]{xuKstabilityFanoVarieties2025} for a detailed discussion. Moreover, the \(L^2\)-norm of test configurations \cite{donaldsonLowerBoundsCalabi2005,blumPropernessKmoduliSpaces2021} defines a \emph{norm on graded points} \cite[Definition 4.1.12]{halpernleistner2022structureinstabilitymodulitheory} of \(\mcM^{\mathrm K}_{n, V}\). Thus, the iterated balancing filtration of Ib\'a\~nez N\'u\~nez \cite[Definition 3.5.8]{ibaneznunezRefinedHarderNarasimhanFiltrations2024} may be defined for any \(X \in \mcM^{\mathrm K}_{n, V}(\C)\).

    By \cite[Proposition 3.5.5 and Remark 3.5.9]{ibaneznunezRefinedHarderNarasimhanFiltrations2024}, to compute the iterated balancing filtration, it suffices to work on a slice \cite{alperLunaEtaleSlice2020}, which is in fact given by \([S/G_\infty^\C]\), where \(S\) is an analytic neighbourhood of \(0 \in H^1(X_\infty, T^{1, 0}X_\infty)\), see for instance \cite[11]{araujoCalabiProblemFano2023}. As such, the \(\xi_i\) are the iterated balancing filtration for the point in \(\mcM^{\mathrm K}_{n, V}\) corresponding to \((X, J)\), and correspond to test configurations of \((X, J)\) with central fibre \(X_\infty\). By \cite{liProperModuliSpaces2019}, K-polystable degenerations are unique up to isomorphism, and hence the \(\xi_i\) are intrinsincally defined, perhaps up to conjugation.

    However, to define the flow on metrics, one must fix a K\"ahler-Einstein metric on the K-polystable limit, corresponding to a choice of maximal compact subgroup of \(G_\infty^\C\). Thus, in \Cref{thm:intro-krf}, one must include a symplectomorphism to account for this choice, which in our setting are determined by the limits of the K\"ahler-Ricci flow and the inverse Monge-Amp\`ere flow.
\end{remark}

\begin{remark}
    In \cite[Theorem 1.2]{lamSemistabilityAsymptoticsGeometric2026}, the author proved that the asymptotics of the Calabi flow on a small deformation of a smooth polarised variety admitting a constant scalar curvature K\"ahler metric are determined by the iterated balancing filtration. In particular, for a small deformation of a K\"ahler-Einstein Fano manifold, both the Calabi flow and the inverse Monge-Amp\`ere flow are determined by the iterated balancing filtration for \(v \in [H^1(X_\infty, T^{1, 0}X_\infty)/G_\infty^\C]\) corresponding to \((X, J)\). However, it is not known that the limiting K\"ahler-Einstein complex structures are the same, and hence the equality is only up to a symplectomorphism.
\end{remark}

We will now briefly discuss the proof of for the K\"ahler-Ricci flow (\Cref{thm:intro-krf}), given the result for the inverse Monge-Amp\`ere flow (\Cref{thm:intro-inv-ma}). The first step is to use the convergence theory of the K\"ahler-Ricci flow, as developed in Chen-Wang \cite{chenSpaceRicciFlows2020}, to reduce to the setting of a small deformation of a K\"ahler-Einstein Fano manifold. We refer to \Cref{subsec:convergence-krf} for further details. 

We then use the observation in \cite[55]{collinsInverseMongeAmpereFlow2022} that when \(\rho\) is small, \(1 - e^\rho = -\rho + O(\rho^2)\), and so the inverse Monge-Amp\`ere flow and the K\"ahler-Ricci flow are formally similar. Let \(H\) denote the \(H\)-functional. We use Perelman's estimates \cite{sesumBoundingScalarCurvature2008}, and the observation by Donaldson \cite[66]{donaldsonDingFunctionalBerndtsson2017} that \(\dv{\mcD}{t} \le -H\) to bound \(-\rho - (1 - e^\rho)\) along the K\"ahler-Ricci flow, assuming a lower bound on the Ding functional. This proves the following result, which combined with \Cref{thm:intro-inv-ma} proves \Cref{thm:intro-krf}.

\begin{theorem}
    [\Cref{thm:inv-ma-kr-flow-comparison}]

    Let \((X, J, \omega)\) be a K-semistable Fano manifold. Let \(\phi(t)\) and \(\psi(t)\) denote the K\"ahler-Ricci flow and the inverse Monge-Amp\`ere flow respectively, starting from \(\phi(0) = \psi(0) = 0\). Then there exists a constant \(C > 0\), such that
    \[d(\phi(t), \psi(t)) < C\]
    for all \(t\).
\end{theorem}

In \Cref{sec:mukai-Umemura}, we will study the example of the Mukai-Umemura threefold. We recall that the Mukai-Umemura threefold is a smooth Fano threefold \(X\), which admits a K\"ahler-Einstein metric \(\omega\). However, the Mukai-Umemura threefold admits a small deformation \(Y\) which does not admit a K\"ahler-Einstein metric \cite[Corollary 1.3]{tianKahlerEinsteinMetricsPositive1997}, which correspond in \(H^1(X, T^{1, 0}X) = \Sym^8\C^2\) to a binary octic with a root of multiplicity at least five. Let \(G_\infty\) denote the group of Hamiltonian isometries of \((X, \omega)\). We prove the following result.

\begin{theorem}
    [\Cref{thm:krf-mukai-umemura}]

    There exists \(\xi \in \mfg_\infty\), such that if \(\phi(t)\) is the K\"ahler-Ricci flow on the deformation \((Y, \omega)\) of the Mukai-Umemura threefold, then there exists a constant \(C > 0\) such that
    \[d(\phi(t), F(\exp(i\log(t)\xi))) < C\]
    for all \(t\).
\end{theorem}

This is a direct application of \Cref{thm:intro-krf}, though in \Cref{sec:mukai-Umemura}, we will determine directly \(\xi\), via the relationship between the deformation theory of the Mukai-Umemura threefold and the classic example in Geometric Invariant Theory of binary forms.

As in \cite{lamSemistabilityAsymptoticsGeometric2026}, the proof of \Cref{thm:intro-inv-ma} relies on reduction to a finite-dimensional slice, and the finite-dimensional result \cite[Theorem 1.4]{lamSemistabilityAsymptoticsGeometric2026}. We state a finite-dimensional analogue of the finite-dimensional reduction below.

Let \((X, \omega)\) be a K\"ahler manifold, and suppose \(G\) is a compact Lie group acting by holomorphic isometries on \(X\), with moment map \(\mu \colon X \to \mfg\). In particular, this induces a holomorphic action of \(G^\C\) on \(X\). We fix a point \(p \in \mu^{-1}(0)\), so that \((G^\C)_p = (G_p)^\C\). Observe that \(G_p^\C/G_p\) embeds into \(G^\C/G\) as a totally geodesic submanifold.

We define \(N_p\) via the orthogonal decomposition \(T_pX = \mfg^\C \cdot p \oplus N_p\). Fix a \(G_p\)-equivariant holomorphic embedding \(\Phi \colon U \to X\), where \(U\) is a neighbourhood of \(0 \in N_p\), and with \(\Phi(0) = p\) and \(\dd\Phi_0 = \id_{N_p}\). Let \(v \in U\) be sufficiently small, with \(0 \in \overline{G_p^\C \cdot v}\). Then we may consider the moment map flows \(\gamma_N(t) \in G_p^\C/G_p\) corresponding to \(v\), and \(\gamma(t) \in G^\C/G\) corresponding to \(x = \Phi(v)\).

\begin{theorem}
    [\Cref{thm:finite-dim-moment-map-flow}] 
    \label{thm:intro-finite-dim-moment-map-flow}
    There exists \(C > 0\), such that
    \[d(\gamma_N(t), \gamma(t)) < C\]
    for all \(t\).
\end{theorem}

We note that the same result was proven by Chen-Sun \cite[Proposition 4.10]{chenCalabiFlowGeodesic2014} under an additional real-analyticity assumption, and an infinite-dimensional analogue forms the key technical step in \cite{chenCalabiFlowGeodesic2014} and in \cite{lamSemistabilityAsymptoticsGeometric2026}. We provide a different proof, which generalises to the infinite-dimensional setting without relying on the technical analysis required in \cite{chenCalabiFlowGeodesic2014,lamSemistabilityAsymptoticsGeometric2026}, which was required to prove an infinite-dimensional analogue of the Marle-Guillemin-Sternberg normal form \cite{marleModeleDactionHamiltonienne1985,guilleminNormalFormMoment1984}. In particular, the infinite-dimensional analogue applies to the K\"ahler-Einstein setting, where the K\"ahler metric and moment map are only defined on the integrable locus. We thus expect this new approach to be useful in other infinite-dimensional settings. We refer to \Cref{rem:finite-dim-moment-map-flow-improvements} for further details.

\subsection{Organisation}

First, in \Cref{sec:moment-map}, we will briefly recall the moment map construction by Donaldson \cite{donaldsonDingFunctionalBerndtsson2017}. Next, in \Cref{sec:deformation-theory}, we recall the deformation theory of K\"ahler-Einstein Fano manifolds. After that, in \Cref{sec:ricci-calabi}, we study the Hessian of the Ricci-Calabi functional, which is then used in \Cref{sec:inv-ma-flow-stability} to prove \Cref{thm:intro-inv-ma-stability}. In \Cref{sec:finite-dim-moment-map-flow}, we prove \Cref{thm:intro-finite-dim-moment-map-flow}. Following the same general strategy, in \Cref{sec:asymp-inv-ma} we prove \Cref{thm:intro-inv-ma}. Next, in \Cref{sec:asymp-kr-flow}, we prove \Cref{thm:intro-krf}. Finally, in \Cref{sec:mukai-Umemura}, we discuss the examples of the Mukai-Umemura threefold and binary forms.

\subsection{Acknowledgements}

I would like to thank my PhD supervisor Ruadha\'i Dervan for suggesting that I study the K\"ahler-Ricci flow with the techniques developed in \cite{lamSemistabilityAsymptoticsGeometric2026}, and for many helpful discussions and comments. 
I would also like to thank Robert Berman, R\'emi Delloque and Yanbo Fang for helpful discussions.

The writing of this paper was completed while I was visiting the Chalmers Tekniska H\"ogskola / G\"oteborgs Universitet and the Centre for Quantum Mathematics at Syddansk Universitet, and I would like to thank Lars Martin Sektnan and Fabian Haiden respectively for their invitation, hospitality and many helpful discussions.

I was supported by a PhD studentship associated to Ruadha\'i Dervan's Royal Society University Research Fellowship (URF{\textbackslash}R1{\textbackslash}201041).

\subsection{AI Declaration}

All of the mathematical ideas, proofs and text in this paper are due to the author. ChatGPT has been used to proof read a prior draft of the paper.

\section{The moment map interpretation for the K\"ahler-Einstein equation}

\label{sec:moment-map}

We will now recall the moment map interpretation for the K\"ahler-Einstein equation, due to Donaldson \cite{donaldsonDingFunctionalBerndtsson2017}. We refer also to Garc\'ia-Prada--Salamon \cite[Section 3]{garcia-pradaMomentMapInterpretation2021} for an alternative construction of the same symplectic form. In this setting, the inverse Monge-Amp\`ere flow arises as the moment map flow.

Let \(U\) be a real vector space of dimension \(2n\). For \(\alpha, \beta \in \Lambda^n(U) \otimes \C\), we define
\[\langle \alpha, \beta\rangle = i^{n^2} \alpha \wedge \bar\beta \in \Lambda^{2n}(U) \otimes \C.\]
This defines a \(\Lambda^{2n}(U) \otimes \C\)-valued indefinite Hermitian form on \(\Lambda^n(U) \otimes \C\). Now suppose that \(U^*\) has a symplectic structure \(\omega \in \Lambda^2(U)\). The set \(M\) of compatible almost complex structures on \(U\) may be identified with an open subset of the Lagrangian Grassmannian \(\LGr(U \otimes \C, \omega_\C)\). Using the Pl\"ucker embedding, we may identify \(M\) with a subset of \(\P(\Lambda^n(U) \otimes \C)\). We let \(N \subseteq \Lambda^n(U) \otimes \C\) denote the cone over \(M\), with the vertex removed.

\begin{lemma}
    [{\cite[59]{donaldsonDingFunctionalBerndtsson2017}}]
    Using the symplectic volume form \(\omega^n\) to identify \(\Lambda^{2n}(U) \cong \R\),
    \begin{enumerate}[(i)]
        \item for all \(\alpha \in N\), \(\langle \alpha, \alpha\rangle > 0\),
        \item the form \(\langle \cdot, \cdot\rangle\) is negative definite on the orthogonal complement of \(\alpha\) in \(T_\alpha N\).
    \end{enumerate}
\end{lemma}

Thus, we obtain the following.

\begin{corollary}
    Letting \(\beta\) denote a tangent vector, the expression
    \[\abs{\frac{\langle\alpha, \beta\rangle}{\langle\alpha, \alpha\rangle}}^2 - \frac{\langle\beta, \beta\rangle}{\langle\alpha, \alpha\rangle}\]
    defines a metric on the tangent space \(T_{[\alpha]}M\). Up to a normalising factor, this is the standard homogeneous K\"ahler structure on \(M\).
\end{corollary}

The above linear algebra construction provides the pointwise construction which we shall now globalise.

Let \((X, \omega)\) be a compact symplectic \(2n\)-manifold, \(L\) a complex line bundle on \(X\), with a hermitian metric, and a unitary connection \(\nabla\), with curvature \(F_\nabla = -i\omega\). Doing the above construction pointwise, we obtain a fibre bundle \(\underline M \to X\), whose fibre over a point is the space of compatible almost complex structures. Thus, the global sections of \(\underline M\) are given by
\[\mcJ = \mcJ(X, \omega) = \Gamma(\underline M),\]
the space of compatible almost complex structures.

Let \(\widehat \mcG\) denote the group of automorphisms of \((L, \nabla)\), covering symplectomorphisms of \((X, \omega)\). The group \(\widehat \mcG\) acts on \(\mcJ\), preserving the natural K\"ahler structure, and has moment map being the Hermitian scalar curvature. This is the theory developed in \cite{donaldsonRemarksGaugeTheory1997,fujikiModuliSpacePolarized1992} for constant scalar curvature K\"ahler metrics. We now consider a different approach, following \cite{donaldsonDingFunctionalBerndtsson2017}.

Consider the space \(\Omega^n(L)\) of \(L\)-valued \(n\)-forms. For \(\alpha, \beta \in \Omega^n(L)\), we define \(\langle \alpha, \beta \rangle \in \Omega^{2n}(X)\), where we use the hermitian form on \(L\) and the symplectic volume form as well. We may then consider the fibre bundle \(\underline N \to X\), with fibre \(N\), coupled to the complex line bundle \(L\). In particular, \(\Gamma(\underline N) \subseteq \Omega^n(L)\), and the cohomological condition \(c_1(X) = c_1(L)\) implies that the space of global sections is non-empty.

\begin{lemma}
    [{\cite[Lemma 1]{donaldsonDingFunctionalBerndtsson2017}}]
    Any section \(\alpha\) of \(\underline N\), with \(\dd_\nabla\alpha = 0\), projects to an integrable complex structure. Conversely, if \(J \in \mcJint\) is an integrable almost complex structure, it has a lift to a section \(\alpha\) of \(\underline N\), with \(\dd_\nabla\alpha = 0\), which is unique up to multiplication by a constant in \(\C^*\).
\end{lemma}

Let \(\widehat\mcJint\) denote the space of sections of \(\underline N\), with \(\dd_\nabla\alpha = 0\). The lemma implies that \(\widehat\mcJint\) is a \(\C^*\)-bundle over \(\mcJint\). Moreover, \(\widehat\mcJint\) is a subspace of \(\Omega^n(L)\), which has a hermitian form given by
\[\llangle \alpha, \beta\rrangle = \int_X\langle\alpha, \beta\rangle.\]
Clearly, for \(\alpha \in \widehat\mcJint\), \(\llangle\alpha,\alpha\rrangle > 0\).

Denote by \(T_\alpha\) the space of forms \(\beta\) with \(\dd_\nabla\beta = 0\), and which at each point \(x \in X\) lie in the corresponding vertical tangent space of \(\underline N\). We may view this as the (Zariski) tangent space to \(\widehat\mcJint\) at \(\alpha\).

\begin{theorem}
    [{\cite[Theorem 1]{donaldsonDingFunctionalBerndtsson2017}}]
    The hermitian form \(-\llangle \cdot, \cdot\rrangle\) is positive definite on the orthogonal complement of \(\alpha\) in \(T_\alpha\).
\end{theorem}

The same construction in the pointwise setting implies that \(-\llangle \cdot, \cdot\rrangle\) induces a positive definite K\"ahler metric on \(\mcJint\).

The group \(\widehat\mcG\) acts on \(\Omega^n(L)\) linearly, and so the moment map is simply given by
\[\alpha \mapsto -\frac{1}{2}\left(H \mapsto \Re\llangle \alpha, R_\alpha H\rrangle\right),\]
for \(\alpha \in \Omega^n(L)\) and \(H \in C^\infty(X)\). The map \(R_\alpha\) is the infinitesimal action of the Lie algebra \(C^\infty(X)\) on \(\Omega^n(L)\). Note that when restricted to forms with \(\dd_\nabla\alpha = 0\), we have that
\[\llangle \alpha, R_\alpha H\rrangle = \llangle \alpha, H\alpha\rrangle.\]
Thus, the moment map for the \(\widehat\mcG\)-action on \(\widehat\mcJint\) is given by
\[\langle\mu_0(\alpha), H\rangle = -\frac{1}{2}\int_X H\langle\alpha, \alpha\rangle.\]
Note here on the left hand side, \(\langle \cdot, \cdot\rangle\) denotes the pairing between \(C^\infty(X)\) and its dual, while on the right hand side, it denotes the hermitian form on \(\Omega^n(L)\). We may write this more succinctly as \(\mu_0(\alpha) = -\frac{1}{2}\langle\alpha, \alpha\rangle\).

Since the \(\widehat{\mcG}\)-action commutes with the \(S^1\)-action, there is an induced moment map for the \(\widehat\mcG\)-action on \(\mcJint\), given by
\[\mu_0([\alpha]) = -\frac{1}{2}\left(\frac{\langle\alpha, \alpha\rangle}{\llangle\alpha, \alpha\rrangle}\right).\]
As usual, we may shift the moment map by a central element, and so we will instead consider
\[\mu([\alpha]) = -\frac{1}{2}\left(\frac{\langle\alpha, \alpha\rangle}{\llangle\alpha, \alpha\rrangle} - V^{-1}\omega^n\right).\]
Dividing by \(\omega^n\) yields a function with mean zero.

\begin{theorem}
    [{\cite[Proposition 1]{donaldsonDingFunctionalBerndtsson2017}}]
    For \([\alpha] \in \mcJint\), we have that \(\mu([\alpha]) = 0\) if and only if the induced K\"ahler metric \(g_{\omega, [\alpha]}\) is K\"ahler-Einstein.
\end{theorem}

In terms of the Ricci potential \(\rho_J\), the moment map is given by
\[\mu(J) = \frac{1}{V}(e^{\rho_J} - 1).\]
As such, the corresponding Kempf-Ness functional is the \emph{Ding functional} \(\mcD\), and the moment map flow is the \emph{inverse Monge-Amp\`ere flow}.

Finally, to conclude, we will explain the relationship between the group \(\widehat \mcG\) in the above moment map picture, and the group \(\mcG = \Ham(X, \omega)\). Observe that we may define a homomorphism \(\widehat \mcG \to \mcG\), by forgetting the action on the line bundle. This gives a short exact sequence
\[\begin{tikzcd}
	1 & {S^1} & {\widehat\mcG} & \mcG & 1
	\arrow[from=1-1, to=1-2]
	\arrow[from=1-2, to=1-3]
	\arrow[from=1-3, to=1-4]
	\arrow[from=1-4, to=1-5]
\end{tikzcd}\]
of groups. The central \(S^1\) acts trivially on \(\mcJint\), and the moment map \(\mu\) already lies in \(C^\infty_0(X, \R)\), and so \(\mu\) also defines a moment map for the \(\mcG\)-action on \(\mcJint\).

\section{Deformation theory}

\label{sec:deformation-theory}

In this section, we will discuss the deformation theory of K\"ahler-Einstein Fano manifolds, following Fujiki-Schumacher \cite{fujikiModuliSpaceExtremal1990} and Chen-Sun \cite{chenCalabiFlowGeodesic2014}. Let \((X, J_0)\) be a Fano manifold, and suppose \(\omega \in 2\pi c_1(X)\) is a K\"ahler metric. As before, we will denote by \(\mcJ = \mcJ(X, \omega)\) the space of compatible almost complex structures, and \(\mcJint \subseteq \mcJ\) the subspace of integrable almost complex structures. 

\subsection{Elliptic complex}

Let \(T^{1, 0}\) denote the holomorphic tangent bundle of \((X, J_0)\). We define
\[C^q = A^{0, q}(T^{1, 0}) \qqtext{and} D^q = A^{0, q}(X).\]
These form elliptic complexes, with differentials given by the \(\delbar\)-operator.

Using the K\"ahler metric \(\omega \in A^{1, 1}(X)\), we may define a morphism of bundles
\[\iota^q \colon \Lambda^q(T^{0, 1})^* \otimes T^{1, 0} \to \Lambda^q(T^{0, 1})^* \otimes (T^{0, 1})^* \to \Lambda^{q+1}(T^{0, 1})^*.\]
Taking global sections, this induces an operator \(\iota^q \colon C^q \to D^{q+1}\).

\begin{lemma}
    [{\cite[Lemmas 2.1, 2.2]{fujikiModuliSpaceExtremal1990}}] The operators \(\iota^q \colon \Lambda^q(T^{0, 1})^* \otimes T^{1, 0} \to \Lambda^{q+1}(T^{0, 1})^*\) and \(\iota^q \colon C^q \to D^{q+1}\) are surjective. Moreover, \(\iota^0\) is an isomorphism.
    
    Taking global sections, the operators \(\iota^\bullet \colon C^\bullet \to D^{\bullet + 1}\) define a morphism of chain complexes. That is, for all \(v \in C^q\), we have
    \[\delbar(\iota(v)) = \iota(\delbar v).\]
\end{lemma}

Now for \(q > 0\), we define
\[B^q = \ker(\iota^q \colon C^q \to D^{q+1}),\]
and we set \(B^0 = C^\infty(X, \C) = D^0\). We obtain the following diagram of cochain complexes, where the rows are exact.
\[\begin{tikzcd}
	& \vdots & \vdots & \vdots & \\
	0 & {B^2} & {C^2} & {D^3} & 0 \\
	0 & {B^1} & {C^1} & {D^2} & 0 \\
	&& {C^0} & {D^1} \\
	&&& {D^0}
	\arrow[from=2-1, to=2-2]
	\arrow[from=2-2, to=1-2]
	\arrow[from=2-2, to=2-3]
	\arrow[from=2-3, to=1-3]
	\arrow[from=2-3, to=2-4]
	\arrow[from=2-4, to=1-4]
	\arrow[from=2-4, to=2-5]
	\arrow[from=3-1, to=3-2]
	\arrow[from=3-2, to=2-2]
	\arrow[from=3-2, to=3-3]
	\arrow[from=3-3, to=2-3]
	\arrow[from=3-3, to=3-4]
	\arrow[from=3-4, to=2-4]
	\arrow[from=3-4, to=3-5]
	\arrow[from=4-3, to=3-3]
	\arrow["\cong", from=4-3, to=4-4]
	\arrow[from=4-4, to=3-4]
	\arrow[from=5-4, to=4-4]
\end{tikzcd}\]

In particular, the map
\[\mcD \colon B^0 = D^0 \to D^1 \to C^0 \to C^1\]
has image contained in \(B^1\). Setting \(d_B^0 = \mcD\), we thus obtain a cochain complex \(B^\bullet\).

\begin{proposition}
    [{\cite[Proposition 2.3]{fujikiModuliSpaceExtremal1990}}] The complex \(B^\bullet\) is elliptic, and the cohomology groups \(H^q(B)\) are finite-dimensional.
\end{proposition}

In particular, in the Fano setting, we have the following result.

\begin{proposition}
    \label{prop:cohomology}
    We have that \(H^q(B) = 0\) for \(q \ge 2\), and that \(H^1(B) \cong H^1(C) = H^1(X, T^{1, 0})\).
\end{proposition}

The proof follows by a diagram chase, as well as the following corollary of the Kodaira and Nakano vanishing theorems.

\begin{lemma}
    We have the following vanishing results:
    \begin{enumerate}[(i)]
        \item for \(q \ge 2\), \(H^q(C) = 0\),
        \item for \(q \ge 1\), \(H^q(D) = 0\).
    \end{enumerate}
\end{lemma}

\subsection{Kuranishi theory}

In \cite{chenCalabiFlowGeodesic2014}, Chen-Sun prove the following Kuranishi theorem \cite{kuranishiNewProofExistence1965}. Suppose \((X, J_0, \omega)\) is cscK, \(\mcG = \Ham(X, \omega)\), and let \(G\) denote the stabiliser of \(J_0\) under the \(\mcG\)-action.

\begin{theorem}
    [{\cite[Lemma 6.1]{chenCalabiFlowGeodesic2014}}] 
    \label{thm:kuranishi}
    There exists a neighbourhood \(U\) of \(0\) in \(H^1(B)\), and a \(G\)-equivariant holomorphic embedding
    \[\Phi \colon U \to \mcJ,\]
    such that
    \begin{enumerate}[(i)]
        \item \(\Phi(0) = J_0\),
        \item if \(v_1, v_2\) are in the same \(G^\C\)-orbit, and \(\Phi(v_1)\) is integrable, then so is \(\Phi(v_2)\),
        \item if \(\Phi(v)\) is integrable, and \(\dd\Phi_v(u)\) is tangent to the \(\mcG^\C\)-leaf at \(\Phi(v)\), then \(u\) is tangent to the \(G^\C\)-orbit at \(v\),
        \item any integrable \(J\) sufficiently close to \(J_0\) is in the \(\mcG^\C\)-leaf of an element in the image of \(\Phi\).
    \end{enumerate}
\end{theorem}

We will defer the proof to \cite{chenCalabiFlowGeodesic2014}, though we will discuss some of the simplifications in the K\"ahler-Einstein Fano setting. Moreover, we will also explain the main ideas in \textit{(iv)}, as we will need them later on.

First, analogous to Kuranishi \cite{kuranishiNewProofExistence1965}, Chen-Sun construct a map \(\kappa \colon H^1(B) \to H^2(B)\), such that \(\Phi(v)\) is integrable if and only if \(\kappa(v) = 0\). Since \(H^2(B) = 0\), we have that \(\Phi(v)\) is integrable for all \(v \in U\).

For \textit{(iv)}, given a sufficiently small vector field \(Y\) on \(X\), we define a diffeomorphism \(F_Y(x) = \exp_x(Y(x))\) on \(X\), where \(\exp\) is the exponential map with respect to the Riemannian metric \(g = g_{\omega, J_0}\). Then (iv) implies that any integrable \(J\) sufficiently close to \(J_0\), may be written as \(J = F_Y^*\Phi(v)\) for some \(v \in U\). We will refer to \cite{chenCalabiFlowGeodesic2014} for the construction of the vector field \(Y\), and its relationship to the \(\mcG^\C\)-action on \(\mcJ\).

\section{The Ricci-Calabi functional}

\label{sec:ricci-calabi}

We recall the \emph{Ricci-Calabi functional} is defined by
\[R(J) = \frac{1}{V}\int_X (e^{\rho_J} - 1)^2\omega^n,\]
which is the norm-squared of the moment map. The goal of this section is to study the properties of this functional. When the complex structure is fixed, the result has been proven by Collins-Hisamoto-Takahashi \cite[Section 2]{collinsInverseMongeAmpereFlow2022} and Nakamura \cite{nakamuraHessianRicciCalabiFunctional2019}. However, for later applications, we will need to consider the case where the complex structure is allowed to vary as well.

The key difference to prior work is a change of coordinates, motivated by the Marle-Guillemin-Sternberg normal form for moment maps \cite{guilleminNormalFormMoment1984,marleModeleDactionHamiltonienne1985}, which we now recall. Let \((M, \omega)\) be a K\"ahler manifold, \(G\) a compact Lie group acting on \(M\) by Hamiltonian isometries, with moment map \(\mu\). Then near \(p \in \mu^{-1}(0)\), the local model is given by an open subset of
\[G \times_{G_0} (\mfm \oplus N),\]
where \(G_0\) is the stabiliser of \(p\), \(\mfm\) is the orthogonal complement of \(\mfg_0\) in \(\mfg\), and \(N\) is the normal to the \(G^\C\)-orbit through \(p\). In particular, by \(G\)-equivariance of the moment map, and \(G\)-invariance of the inner product on \(\mfg\), the norm-squared of the moment map is constant along \(G\)-orbits. Thus, a natural choice of coordinates is to restrict to the slice \(\mfm \oplus N\).

We now return to the infinite-dimensional setting. Let \((X, J_0, \omega)\) be a K\"ahler-Einstein Fano manifold. For any \(\Omega \in [\omega]\), and \(J \in \mcJint(X, \Omega)\), we define the map
\[M(J, \Omega) = \frac{1}{V}(e^{\rho_{J, \Omega}} - 1).\]
For \(\Omega\) fixed, this is the moment map for the \(\Ham(X, \Omega)\)-action on \(\mcJint(X, \Omega)\). We observe that if \(F\) is a diffeomorphism of \(X\), with \(F^*[\omega] = [\omega]\), then \(M(F^*J, F^*\Omega) = F^*M(J, \Omega)\).

For \(J, \Omega\) as above, and \(\phi \in C^\infty(X, \R)\), we define
\[\Omega_{J, \phi} = \Omega + i\del_J\delbar_J\phi.\]
Then \((J, \phi) \mapsto M(J, \Omega_{J, \phi})\) defines a map from \(\mcJint(X, \Omega) \times C^\infty(X, \R)\) to \(C^\infty(X, \R)\), which has mean zero with respect to the volume form \(\Omega^n\). Motivated by the Marle-Guillemin-Sternberg normal form, we would like to have a map defined on \(N \oplus \mfm\). The first step is provided by the Kuranishi map, as in \Cref{thm:kuranishi}. Let \(\Phi \colon U \to \mcJint(X, \omega)\) denote the Kuranishi map, and we write \(J_v = \Phi(v)\), and \(\Omega_{v, \phi} = \omega + i\del_v\delbar_v\phi\).

Suppose \(J \in \mcJint\) is sufficiently close to \(J_0\). Then by \Cref{thm:kuranishi}, there exists a diffeomorphism \(F\), such that \(F^*J = J_v\) for some \(v \in U\). Moreover, \(F\) is homotopic to the identity, and so \(F^*\omega\) is cohomologous to \(\omega\), and so \(F^*\omega = \Omega_{v, \phi}\) for some \(\phi \in C^\infty_0(X, \R)\).

In practice, we will need something slightly stronger. Let \(\mfg = C^\infty_0(X, \R) = \Lie(\mcG)\), and let \(\mfg_0 = \ker(\mcD_{J_0, \omega})\) denote the Lie algebra of the stabiliser \(G\) of \(J_0\). We let \(\mfm\) denote the \(L^2\)-orthogonal complement of \(\mfg_0\) in \(\mfg\). The analogue of the Marle-Guillemin-Sternberg local model is provided by the following lemma.

\begin{lemma}
    Any \(J \in \mcJint\) sufficiently close to \(J_0\) can be written as \(J = (F^{-1})^*J_v\), for some \(v \in U\) and diffeomorphism \(F\) homotopic to the identity. Moreover, \(F^*\omega = \Omega_{v, \phi}\) for some \(\phi \in \mfm\).
\end{lemma}

\begin{proof}
    Most of the statement already follows from the above discussion, and it remains to show that we may take \(\phi \in \mfm\). To start, we have \((J_v, \Omega_{v, \phi})\), for some \(v \in U\) and \(\phi \in C^\infty_0(X, \R)\). For \(\eta \in \mfg_0\) small, we let
    \[v_t = \exp(it\eta)\cdot v \in U.\]
    In particular, by local \(G^\C\)-equivariance of \(\Phi\), we have that
    \[\dv{t}J_{v_t} = J_{v_t}\mcL_{X_\eta}J_{v_t} = \mcL_{J_{v_t}X_\eta}J_{v_t}.\]

    Define the diffeomorphisms \(F_t\) by the ODE
    \[\begin{cases}
        \dv{t}F_t &= -J_{v_t}X_\eta \circ F_t \\
        F_0 &= \id.
    \end{cases}\]

    Then we have that \(F_t^*J_{v_t} = J_v\), and so \((X, J_{v_t}, \Omega_t = (F_t^{-1})^*\Omega_{v, \phi})\) is K\"ahler, with \([\Omega_t] = [\omega]\). Thus, we may write
    \[\Omega_t = \omega + i\del_{v_t}\delbar_{v_t}\psi_t,\]
    where \(\psi_t \in C^\infty_0(X, \R)\). Set
    \[S(\eta, v, \phi) = \pr_{\mfg_0}(\psi_1).\]

    Computing the derivative of \(S\) at \((0, 0, 0)\), we have that
    \[\dd S_{0, 0, 0}(\eta, 0, 0) = -2\eta,\]
    and so by the implicit function theorem (in appropriate Sobolev completions), we may find \(\eta = \eta(v, \phi)\), such that \(S(\eta(v, \phi), v, \phi) = 0\). Now observe that \((F_1^*J_{v_1}, F_1^*\Omega_1) = (J_v, \Omega_{v, \phi})\), and \(\Omega_1 = \Omega_{v_1, \psi_1}\) satisfies \(\pr_{\mfg_0}(\psi_1) = 0\).
\end{proof}

As such, we will consider the map
\begin{align*}
    \mcM \colon U \times \mfm &\to C^\infty(X, \R) \\
    (v, \phi) &\mapsto M(J_v, \Omega_{v, \phi}).
\end{align*}
Below, projections, \(\mfg_0\) and \(\mfm\) are defined with respect to the volume form \(\omega^n\).

Analogously, we generalise the Ricci-Calabi functional to pairs,
\[R(J, \Omega) = \frac{1}{V}\int_X(e^{\rho_{J, \Omega}} - 1)^2\Omega^n.\]
This is invariant under diffeomorphisms. For the same reason as above, we will consider the map
\[\mcR(v, \phi) = R(J_v, \Omega_{v, \phi}).\]

In the remainder of this section, we will study the linearisation and Hessian of \(\mcM\) and \(\mcR\). Let us define
\[\theta_{v, \phi} = e^{\rho_{v, \phi}}, \quad q_{v, \phi} = \frac{\Omega^n_{v, \phi}}{\omega^n} \qqtext{and} a_{v, \phi} = \frac{e^{\rho_v - \phi}}{\frac{1}{V}\int_X e^{\rho_v - \phi}\omega^n},\]
where \(\rho_{v, \phi} = \rho_{J_v, \Omega_{v, \phi}}\) and \(\rho_v = \rho_{v, 0}\).
 
\begin{lemma}
    We have that \(\theta = a/q\).
\end{lemma}

\begin{proof}
    This follows from
    \[\rho_{v, \phi} = \rho_v - \phi - \log(\frac{\Omega^n_{v, \phi}}{\omega^n}) - \log(\frac{1}{V}\int_X e^{\rho_v - \phi}\omega^n).\]
\end{proof}

Moreover, we have that
\[\frac{1}{V}\int_Xq\omega^n = \frac{1}{V}\int_Xa\omega^n = 1,\]
and so
\[\mcR(v, \phi) = \frac{1}{V}\int_X\frac{a^2}{q}\omega^n - 1.\]
We will now linearise \(\mcR\) in the \(\mfm\)-direction.

\begin{lemma}
    \label{lem:deriv-q-a}
    We have that
    \begin{align*}
        \dd q_{v, \phi}(0, \psi) &= -q\Delta_{v, \phi}\psi, \\
        \dd a_{v, \phi}(0, \psi) &= a\left(-\psi + \frac{1}{V}\int_X a\psi\omega^n\right).
    \end{align*}
\end{lemma}
Thus, we have that
\[\dd\mcR_{v, \phi}(0, \psi) = \frac{1}{V}\int_X\frac{a^2}{q}\left(-2\psi + \frac{2}{V}\int_Xa\psi\omega^n + \Delta_{v, \phi}\psi\right)\omega^n,\]
which we may write as
\[\dd \mcR_{v, \phi}(0, \psi) = \frac{1}{V}\langle S(v, \phi), \psi\rangle_{L^2(\omega^n)},\]
where
\begin{align*}
    S(v, \phi) &= -2\frac{a^2}{q} + \frac{2a}{V}\int_X\frac{a^2}{q}\omega^n + q\Delta_{v, \phi}(\theta^2) \\
    &=q\left(\Delta_{v, \phi}(\theta^2) + 2(\mcR(v, \phi) + 1)\theta - 2\theta^2\right).
\end{align*}
In particular, the gradient in the \(\mfm\)-direction is given by \(V^{-1}\pr_\mfm S(v, \phi)\). 

We next study the Hessian of \(\mcR\) at \((0, 0)\). We note that when the complex structure is fixed, the same result has been shown by Nakamura \cite[Theorem 1.1]{nakamuraHessianRicciCalabiFunctional2019}.

\begin{lemma}
    For \(w_1, w_2 \in H^1(B)\), and \(\psi_1, \psi_2 \in \mfm\), we have that
    \begin{align*}
        \dd\theta_{0, 0}(w_1, \psi_1) &= (\Delta_0 - 1)\psi_1 \\
        \dd^2\mcR_{0, 0}((w_1, \psi_1), (w_2, \psi_2)) &= \frac{2}{V}\langle (\Delta_0 - 1)\psi_1, (\Delta_0 - 1)\psi_2\rangle_{L^2(\omega^n)}.
    \end{align*}
\end{lemma}

\begin{proof}
    We observe that as \(\theta = a/q\), and \(a_{0, 0} = q_{0, 0} = 1\), the result for \(\dd\theta_{0, 0}(0, \psi_1)\) follows from \Cref{lem:deriv-q-a}. It thus remains to understand the variation of \(\theta\) as we vary \(v\). For this, from the definition of the Ricci potential \(\rho\), we have that
    \[\Ric(\omega) - \omega = i\del\delbar \rho.\]
    Taking \(-i\Lambda_\omega\) of this equation, we obtain that
    \[\Delta\rho = n - S,\]
    where \(S\) is the scalar curvature. Thus, we have that
    \[\Delta(\delta\rho) = -\delta S - (\delta\Delta)\rho.\]
    Since \(\rho_{0, 0} = 0\), this means that \(\Delta(\delta \rho) = -\delta S\). But we recall that \(\dd S_{J_0}(v) = 2\Im(\mcD_0^*v)\). The Kuranishi map has derivative \(\id\) at \(0\), and \(v \in H^1\) implies that \(\delta S = 0\). This means that \(\delta\rho\) is a constant, and differentiating the normalisation condition, we get that \(\delta\rho = 0\), which in turn implies that \(\delta\theta = 0\).

    For \(\dd^2\mcR_{0, 0}\), we observe that
    \[\mcR(v, \phi) = \frac{1}{V}\int_X(\theta - 1)^2\Omega_{v, \phi}^n,\]
    and as \(\theta_{0, 0} = 1\), any term in the second derivative containing \(\theta - 1\) vanishes, and the result then follows.
\end{proof}

The Bochner identity implies that \(\mcD^*\mcD = \Delta(\Delta - 1)\). Since any function in \(\mfg\) has mean zero, this means that \(\mfg_0 = \ker(\Delta - 1)\). In particular, since \(\mfm\) is the \(L^2\)-orthogonal complement of \(\mfg_0\), we have some \(C > 0\) such that
\[\norm{(\Delta - 1)\psi}_{L^2}^2 \ge C\norm{\psi}_{L^2_2}^2,\]
for all \(\psi \in \mfm\).

We let \(Y = H^1(B) \oplus \mfm_2\), with the induced norm. Then for \((v, \phi)\) sufficiently small, we have the following \emph{uniform} estimates
\begin{align*}
    \abs{\dd^2\mcR_{v, \phi}(\eta_1, \eta_2)} &\le C \norm{\eta_1}_Y\norm{\eta_2}_Y \\
    \dd^2\mcR_{v, \phi}((0, \psi), (0, \psi)) &\ge C\norm{\psi}_{L^2_2}^2.
\end{align*}

\section{Stability of the inverse Monge-Amp\`ere flow}

\label{sec:inv-ma-flow-stability}

In this section, we will prove a stability result for the inverse Monge-Amp\`ere flow, as follows. Suppose as before that \((X, J, \omega)\) is a Fano manifold. We recall that the inverse Monge-Amp\`ere flow for K\"ahler potentials is given by
\begin{equation}
    \label{eqn:inv-ma-flow-potentials}
    \pdv{\phi}{t} = 1 - e^{\rho_\phi}.
\end{equation}

On the other hand, we may define a flow on the space of integrable compatible complex structures, as follows
\begin{equation}
    \label{eqn:inv-ma-flow-complex}
    \pdv{J}{t} = -\frac{1}{2}J(t)\mcD_{J(t)}e^{\rho_{J(t)}}.
\end{equation}

These two flows are essentially equivalent.
\begin{lemma}
    \label{lem:inv-ma-flow-equiv}
    Any solution to \cref{eqn:inv-ma-flow-potentials} induces a solution to \cref{eqn:inv-ma-flow-complex}. Any solution to \cref{eqn:inv-ma-flow-complex} induces a solution to \cref{eqn:inv-ma-flow-potentials}, provided \(J(t)\) is integrable for all \(t\).
\end{lemma}

The proof is identical to that of \cite[Lemma 5.1]{chenCalabiFlowGeodesic2014} for the Calabi flow, which we include for later use.

\begin{proof}
    Given a path \(\phi(t) \in \mcH\), we consider the time dependent vector field \(X(t) = -\frac{1}{2}\nabla_{\phi(t)}\dot\phi(t)\). Let \(f_t\) be the family of diffeomorphisms generated by \(X(t)\). Then \(f_t^*(\omega + i\del\delbar\phi(t)) = \omega\), and if we let \(J(t) = f_t^*J\), then
    \[\dv{t}J(t) = -\frac{1}{2}J(t)\mcD_{J(t)}\dot\phi(t).\]

    Conversely, suppose \(J(t)\) solves \Cref{eqn:inv-ma-flow-complex}. Then we consider the vector field \(X(t) = -\frac{1}{2}\nabla_{J(t)}e^{\rho_{J(t)}}\), with induced diffeomorphisms \(f_t\). Then \(f_t^*J(t) = J\), and \(f_t^*\omega = \omega + i\dd J(0) \dd\phi(t)\), where \(\phi(t)\) solves \Cref{eqn:inv-ma-flow-potentials}.
\end{proof}

\begin{theorem}
    [{\cite[Theorem 1.3]{collinsInverseMongeAmpereFlow2022}}] A solution \(\phi(t)\) to \cref{eqn:inv-ma-flow-potentials} exists for all time.
\end{theorem}

In particular, by \Cref{lem:inv-ma-flow-equiv}, we have that a solution \(J(t)\) to \cref{eqn:inv-ma-flow-complex} exists for all time. The main result of this section is the following.

\begin{theorem}
    \label{thm:inv-ma-flow-stability}
    Suppose \((X, J_0, \omega)\) is a K\"ahler-Einstein Fano manifold. Then there exists \(k \gg 0\), and a \(C^{k+10, \lambda}\)-neighbourhood \(\mcU\) of \(J_0\) in \(\mcJint\), such that for any \(J \in \mcU\), the inverse Monge-Amp\`ere flow (\cref{eqn:inv-ma-flow-complex}) with \(J(0) = J\) converges polynomially fast to a K\"ahler-Einstein complex structure \(J_\infty\) in the \(C^{k, \lambda}\)-topology. Up to a Hamiltonian diffeomorphism, we may assume that \(J_\infty\) is smooth, and that the convergence is in the smooth topology.
\end{theorem}

\begin{remark}
    In \cite[Theorem 1.3]{collinsInverseMongeAmpereFlow2022}, Collins-Hisamoto-Takahashi prove that if \((X, J_0)\) admits a K\"ahler-Einstein metric, then the inverse Monge-Amp\`ere flow on \((X, J_0)\) converges to a K\"ahler-Einstein metric weakly in the sense of currents, modulo automorphisms. In recent work, Yao \cite{yaoSmoothConvergenceInverse2026} and Klemyatin \cite{klemyatinPrioriEstimatesParabolic2026} proved that the convergence is in fact smooth.
    
    By contrast, we allow the complex structure to vary, at the expense of restricting to a neighbourhood of a K\"ahler-Einstein complex structure.
\end{remark}

We will follow the general strategy of \cite[Theorem 5.3]{chenCalabiFlowGeodesic2014}, which proves the analogous result for the Calabi flow. In particular, the main ingredient is the following {\L}ojasiewicz inequality.

\begin{theorem}
    \label{thm:lojasiewicz-inv-ma}
    Suppose \((X, J_0, \omega)\) is a K\"ahler-Einstein Fano manifold. Then there exists \(k \gg 0\), and an \(L^2_k\)-neighbourhood \(\mcU\) of \(J_0\) in \(\mcJint\), constants \(C_1, C_2 > 0\), \(\alpha \in [1/2, 1)\), such that for any \(J \in \mcU\), we have that
    \[C_1R(J)^\alpha \le \norm{\mcD_Je^{\rho_J}}_{\Don, J} \le C_2\norm{\mcD_Je^{\rho_J}}_{L^2(\omega, J)}.\]
\end{theorem}

\subsection{{\L}ojasiewicz inequality}

\label{sec:lojasiewicz}

Let us define
\[N(J, \Omega) = \norm{\mcD_{J, \Omega}e^{\rho_{J, \Omega}}}_{\Don, \Omega, J}.\]
By the same reasoning as for \(R(J, \Omega)\), the function \(N(J, \Omega)\) is invariant under diffeomorphisms. Similarly, we set
\[\mcN(v, \phi) = N(J_v, \Omega_{v, \phi}).\]

By our computation of the Hessian of \(\mcR\), the derivative at \((0, 0)\) of the map 
\[\pr_\mfm S(v, \phi) \colon \mfm_{k+2} \to \mfm_{k-2}\] 
in the \(\mfm\)-direction is given by \(2(\Delta_0 - 1)^2\), which is an isomorphism. In particular, by the analytic implicit function theorem, we may find a real analytic map \(\sigma \colon U \to \mfm_{k+2}\), where \(U \subseteq H^1(B)\) is a neighbourhood of \(0\), such that
\[\sigma(0) = 0, \quad \dd\sigma_0 = 0 \text{ and } \pr_\mfm S(v, \sigma(v)) = 0\]
for all \(v \in U\).

We now set \(f(v) = \mcR(v, \sigma(v))\). Then \(f\) is a real analytic function on \(U\), with
\[\dd f_v(w) = \dd\mcR_{v, \sigma(v)}(w, 0).\]
In particular, \(f(0) = 0\) and \(\dd f_0 = 0\). Thus, by the {\L}ojasiewicz inequality \cite{lojasiewiczProprieteTopologiqueSousensembles1963} for real analytic functions, perhaps after shrinking \(U\), there exist constants \(C > 0\) and \(\alpha \in [1/2, 1)\), such that
\[\abs{\dd f_v} \ge C\abs{f(v)}^\alpha.\]

To prove \Cref{thm:lojasiewicz-inv-ma}, it remains to estimate both sides in terms of the quantities \(R(J, \Omega)\) and \(N(J, \Omega)\). The main tool is the following gradient estimate.

\begin{proposition}
    \label{prop:gradient-estimate}
    There exists a (uniform) constant \(C > 0\), such that
    \[\abs{\dd\mcR_{v, \phi}(w, \psi)} \le C\mcN(v, \phi)(\abs{w} + \norm{\psi}_{L^2_2}).\]
\end{proposition}

First, we have a comparison between the norm defined by Donaldson and the usual \(L^2\) norm, as follows.

\begin{lemma}
    For any \(A \in T_{J_v}\mcJint(X, \Omega_{v, \phi})\), we have
    \[\norm{A}_{\Don, J_v, \Omega_{v, \phi}} \le C\norm{A}_{L^2(J_0, \omega_0)}.\]
\end{lemma}

\begin{proof}
    As we will consider the complex structure and symplectic form as being fixed, we will write \(J = J_v\) and \(\Omega = \Omega_{v, \phi}\). The constant being uniform in \((v, \phi)\) will follow from continuity.

    Let \(\alpha \in \widehat\mcJint\) denote a lift of \(J\), and let \(\nu = \langle\alpha, \alpha\rangle \in \Omega^{2n}(X)\). We recall from \cite[65]{donaldsonDingFunctionalBerndtsson2017} that \(\nu\) is a positive multiple of \(e^{\rho_{J, \Omega}}\Omega^n\). As \(\alpha\) is unique up to scaling by a constant in \(\C^*\), we choose this constant so that
    \[\nu = \frac{1}{V}e^{\rho_{J, \Omega}}\Omega^n.\]

    Next, we choose a lift \(\widehat A \in T_\alpha\) of \(A\). In particular, we have that \(\dd_\nabla\widehat A = 0\). Let us decompose
    \[\widehat A = f\alpha + \beta,\]
    where \(\langle \beta, \alpha\rangle = 0\). Then
    \[\langle \widehat A, \widehat A\rangle = \abs{f}^2\langle\alpha,\alpha\rangle + \langle \beta, \beta\rangle = \abs{f}^2\nu + \langle \beta, \beta\rangle.\]
    By subtracting a multiple of \(\alpha\), we may assume that \(\llangle \widehat A, \alpha\rrangle = 0\).

    In particular, by pointwise orthogonality, \(\beta\) is a \((n-1, 1)\)-form with respect to \(J\). Fixing a local unitary frame, we may write
    \[\beta = \beta^i_{\bar j}\bar\theta^j \wedge \iota_{e_i}\alpha.\]
    Then there exists a constant \(C > 0\), such that
    \[-\frac{\langle\beta, \beta\rangle}{\Omega^n} \le C\abs{A}^2\]
    pointwise, as the matrix \(\beta^i_{\bar j}\) is complex symmetric, by compatibility with \(\Omega\). Integrating this, we obtain that
    \[-\llangle \beta, \beta\rrangle \le C\norm{A}_{L^2}^2.\]

    But then
    \[-\llangle \widehat A, \widehat A\rrangle \le -\llangle\beta, \beta\rrangle \le C\norm{A}_{L^2}^2,\]
    as \(\abs{f}^2\nu \ge 0\).
\end{proof}

Fix \(v, \phi\). Considering a variation \((v + \delta v, \phi + \delta\phi)\), we let \(\delta J = \dd\Phi_v(\delta v)\) denote the variation in the complex structure. Then we have that \(\delta\Omega = \dd\xi\), where
\[\xi = -\frac{1}{2}\left(\dd(\delta\phi) \circ J + \dd\phi \circ (\delta J)\right).\]
Define a vector field \(Y\) by \(\iota_Y\Omega = -\xi\). Then by Cartan's formula,
\[\delta\Omega + \mcL_Y\Omega = 0.\]

Let \(A = \delta J + \mcL_Y J_v \in T_{J_v}\mcJint(X, \Omega)\). We recall that we defined the functional \(\mcR(v, \phi) = R(J_v, \Omega_{v, \phi})\).

\begin{lemma}
    We have that
    \[\dd\mcR_{v, \phi}(\delta v, \delta\phi) = \dd R_{J_v, \Omega_{v, \phi}}(A, 0).\]
\end{lemma}

\begin{proof}
    By diffeomorphism invariance of \(R\), it follows that
    \[\dd R_{J, \Omega}(\mcL_YJ, \mcL_Y\Omega) = 0.\]
    We now compute
    \begin{align*}
        \dd\mcR_{v, \phi}(\delta v, \delta\phi) &= \dd R_{J_v, \Omega_{v, \phi}}(\delta J, \delta\Omega) \\
        &= \dd R_{J_v, \Omega_{v, \phi}}(A, \delta\Omega + \mcL_Y\Omega) \\
        &= \dd R_{J_v, \Omega_{v, \phi}}(A, 0)
    \end{align*}
    as required.
\end{proof}

Next, assuming that \((v, \phi)\) are sufficiently small, we have the estimates
\begin{align*}
    \norm{Y}_{L^2_1} &\le C\norm{\xi}_{L^2_1} \le C\left(\norm{\delta\phi}_{L^2_2} + \abs{\delta v}\norm{\phi}_{L^2_2}\right) \le C\left(\norm{\delta\phi}_{L^2_2} + \abs{\delta v}\right),\\
    \norm{A}_{L^2} &\le C\left(\norm{\delta\phi}_{L^2_2} + \abs{\delta v}\right).
\end{align*}

Finally, as \(J \mapsto R(J, \Omega)\) is the norm-squared of the moment map, we have that
\[\abs{\dd R_{J, \Omega}(A, 0)} \le C\norm{\mcD_{J, \Omega}e^{\rho_{J, \Omega}}}_{\Don, J, \Omega}\norm{A}_{\Don, J, \Omega}.\]

Using this, we may now prove \Cref{prop:gradient-estimate}.

\begin{proof}
    [Proof of \Cref{prop:gradient-estimate}]
    We may compute directly, as follows.
    \begin{align*}
        \abs{\dd R_{v, \phi}(\delta v, \delta\phi)} &= \abs{\dd R_{J_v, \Omega_{v, \phi}(A, 0)}} \\
        &\le C\mcN(v, \phi)\norm{A}_{\Don, J_v, \Omega_{v, \phi}} \\
        &\le C\mcN(v, \phi)\norm{A}_{L^2} \\
        &\le C\mcN(v, \phi)\left(\norm{\delta\phi}_{L^2_2} + \abs{\delta v}\right).
    \end{align*}
\end{proof}

Finally, we may now prove \Cref{thm:lojasiewicz-inv-ma}.

\begin{proof}
    [Proof of \Cref{thm:lojasiewicz-inv-ma}]

    Recall that we defined \(f(v) = \mcR(v, \sigma(v))\), and by the finite-dimensional {\L}ojasiewicz inequality, we have some \(C > 0\), and \(\alpha \in [1/2, 1)\), such that
    \[\abs{\dd f_v} \ge C\abs{f(v)}^\alpha,\]
    for \(v\) sufficiently small.

    We note that the space of K\"ahler potentials is convex, and so we consider the path
    \[\phi_t = (1 - t)\sigma(v) + t\phi \in \mfm.\]
    Define \(q(t) = \mcR(v, \phi_t)\). The chain rule implies that
    \[q'(t) = \dd\mcR_{v, \phi_t}(0, \psi) \qqtext{and}q''(t) = \dd^2\mcR_{v, \phi_t}((0, \psi), (0, \psi)),\]
    where \(\psi = \phi - \sigma(v)\). Moreover,
    \[q'(0) = \dd\mcR_{v, \sigma(v)}(0, \psi) = \frac{1}{V}\langle \pr_\mfm S(v, \sigma(v)), \psi\rangle_{L^2(\omega^n)} = 0,\]
    as \(\pr_\mfm S(v, \sigma(v)) = 0\) by the definition of \(\sigma\). Thus,
    \[\dd \mcR_{v, \phi}(0, \psi) = q'(1) = \int_0^1q''(t)\dd t.\]
    In particular, we obtain a bound
    \[\dd\mcR_{v, \phi}(0, \psi) \ge C\norm{\psi}_{L^2_2}^2.\]
    
    On the other hand, from \Cref{prop:gradient-estimate}, we have that
    \[\abs{\dd\mcR_{v, \phi}(0, \psi)} \le C\mcN(v, \phi)\norm{\psi}_{L^2_2},\]
    and so \(\norm{\psi}_{L^2_2} \le C\mcN(v, \phi)\).

    Next, for \(w \in H^1(B)\), we define \(s(t) = \dd\mcR_{v, \phi_t}(w, 0)\). Then
    \[s'(t) = \dd^2\mcR_{v, \phi_t}((w, 0), (0, \psi)).\]
    Then
    \[\dd\mcR_{v, \phi}(w, 0) - \dd\mcR_{v, \sigma(v)}(w, 0) = s(1) - s(0) = \int_0^1s'(t)\dd t.\]
    Thus, by our uniform estimate,
    \[\abs{\dd\mcR_{v, \phi}(w, 0) - \dd\mcR_{v, \sigma(v)}(w, 0)} \le C\abs{w}\norm{\psi}_{L^2_2}.\]

    Taking the supremum over all \(\abs{w} = 1\), it follows that
    \begin{align*}
        \abs{\dd f_v} &\le C\left(\abs{\dd\mcR_{v, \phi}(\cdot, 0)}_{H^1(B) \to \R} +  \norm{\psi}_{L^2_2}\right) \\
        &\le C\left(\abs{\dd\mcR_{v, \phi}(\cdot, 0)}_{H^1(B) \to \R} + \mcN(v, \phi)\right).
    \end{align*}
    Using \Cref{prop:gradient-estimate} again, we have that \(\abs{\dd\mcR_{v, \phi}(\cdot, 0)}_{H^1(B) \to \R} \le C\mcN(v, \phi)\), and so
    \[\abs{\dd f_v} \le C\mcN(v, \phi).\]

    On the other hand, \(\mcR(v, \phi) - f(v) = q(1) - q(0)\), and so
    \[\mcR(v, \phi) - f(v) = \int_0^1\left(\int_0^t q''(s)\dd s\right)\dd t,\]
    and so by the same reasoning as before,
    \[\abs{f(v) - \mcR(v, \phi)} \le C\norm{\psi}_{L^2_2}^2.\]

    Assume \((v, \phi)\) is sufficiently small, so that \(\norm{\psi}_{L^2_2} < 1\). Then as \(t \mapsto t^\alpha\) is subadditive, and that \(2\alpha \ge 1\), we have that
    \begin{align*}
        \mcR(v, \phi)^\alpha &\le C(f(v) + \norm{\psi}^2_{L^2_2})^\alpha \\
        &\le C(f(v)^\alpha + \norm{\psi}_{L^2_2}^{2\alpha}) \\
        &\le C(\abs{\dd f_v} + \norm{\psi}_{L^2_2}) \\
        &\le C\mcN(v, \phi)
    \end{align*}
    as required.
\end{proof}

\subsection{Stability}

Next, we will prove \Cref{thm:inv-ma-flow-stability}. Fix \(\lambda \in (0, 1)\). Let \(\mcU_{k, \delta}\) denote the space of integrable \(C^{k, \lambda}\) compatible complex structures, with \(\norm{J - J_0}_{C^{k, \lambda}} < \delta\). We will assume that \(k\) is sufficiently large, and \(\delta\) is sufficiently small, so that the Sobolev constants are uniformly bounded. We note that the \(C^{k, \lambda}\)-norms are uniformly equivalent.

The key technical result we will need is the following.

\begin{proposition}
    \label{prop:inv-ma-flow-stability}
    There exist \(\delta_2 > \delta_1 > 0\), such that for any \(J \in \mcU_{k+10, \delta_1}\), the inverse Monge-Amp\`ere flow \(J(t)\) starting from \(J\) will remain in \(\mcU_{k, \delta_2}\) for all \(t\).
\end{proposition}

The first result which we will need is the following curvature estimate. Let \(\phi(t)\) denote the corresponding flow on K\"ahler potentials, and \(g(t)\) the corresponding flow of Riemannian metrics. From the equation \(\Delta\rho = n - S\), elliptic theory provides a bound on the Ricci potential \(\rho\). In turn, this provides estimates on the diffeomorphisms \(f_t\) constructed in the proof of \Cref{lem:inv-ma-flow-equiv} on fixed length time intervals. Using local holomorphic charts as in Hein-Tosatti \cite[Proposition 2.2]{heinHigherorderEstimatesCollapsing2020}, and the parabolic Evans-Krylov estimate and Schauder estimates as in Collins-Hisamoto-Takahashi \cite[Proposition 2.7 and Corollary 2.8]{collinsInverseMongeAmpereFlow2022}, we obtain the an interior (in time) estimate on \(\norm{\phi(t)}_{C^{l, \lambda}}\) for any \(l\). As a result, we obtain the following.

\begin{lemma}
    Suppose \(J(t) \in \mcU_{k, \delta}\) for \(t \in [0, T)\). Then for any integer \(l \ge 0\), and \(0 < \tau < T\), there exists a constant \(C_{l, \tau}\), independent of \(T\), such that
    \[\norm{\nabla^l_{g(t)}\Rm(g(t))}_{L^\infty(g(t))} \le C_{l, \tau}\]
    for all \(\tau \le t < T\).
\end{lemma}

Next, we will need to prove a length estimate for the inverse Monge-Amp\`ere flow, following Chen-Sun \cite[430]{chenCalabiFlowGeodesic2014}. We will first need the following interpolation inequality.

\begin{lemma}
    \label{lem:inv-ma-flow-interpolation}
    Suppose \(J(t) \in \mcU_{k, \delta}\) for \(t \in [0, T)\). Then for any integer \(l \ge 0\), \(0 < \beta < 1\) and\(0 < \tau < T\), there exists \(C_{l,\beta, \tau}\), independent of \(T\), such that
    \[\norm{\dot J(t)}_{L^2_l(g(t))} \le C_{l,\beta, \tau}\norm{\dot J(t)}_{\Don, J(t), \omega}^\beta.\]
\end{lemma}

Define the twisted Laplacian \(L_\rho\) by
\[L_\rho f = -e^{-\rho}\nabla_i(e^\rho g^{i\bar j}\nabla_{\bar j}f).\]
This is a self-adjoint elliptic operator, with respect to the measure \(\dd\mu = V^{-1}e^\rho\omega^n\), and the kernel consists of the constants. Moreover, the first non-zero eigenvalue \(\lambda_1\) satisfies \(\lambda_1 \ge 1\) \cite[Proposition 2.4]{collinsInverseMongeAmpereFlow2022}.

\begin{remark}
    The operator \(L_\rho\) has played an important role in the study of the K\"ahler-Ricci flow, see for example \cite{phongStabilityConvergenceKahlerRicci2006,phongKahlerRicciFlowOperator2009,zhangKahlerRicciFlow2011}. In \cite{collinsInverseMongeAmpereFlow2022}, it was used to determine the properties of the Ding functional along the inverse Monge-Amp\`ere flow.
\end{remark}

Moroever, if \(f\) is a smooth function with \(\int_X f\dd\mu = 0\), then Donaldson has shown \cite[Equation (19)]{donaldsonDingFunctionalBerndtsson2017} that
\[\norm{\mcD_J f}_{\Don}^2 = \langle (L_\rho - 1)f, f\rangle_{L^2(\dd\mu)}.\]

\begin{proof}
    [Proof of \Cref{lem:inv-ma-flow-interpolation}]
    Recall we defined \(\theta = e^\rho\). We define \(f = \theta - \int_X\theta\dd\mu\), so that we may express in an eigenbasis
    \[f = \sum_j a_j \phi_j,\]
    where \(L_\rho \phi_j = \lambda_j\phi_j\), with \(\lambda_j \ge 1\). Then we have that
    \begin{align*}
        \norm{\mcD_Jf}_{\Don}^2 &= \sum_j(\lambda_j - 1)\abs{a_j}^2 \\
        \norm{\mcD_Jf}_{L^2(\dd\mu)}^2 &= C\sum_j \lambda_j(\lambda_j - 1)\abs{a_j}^2,
    \end{align*}
    where the second equation holds by a weighted Bochner formula.

    Fix an integer \(m \ge 2\). Then H\"older's inequality implies that
    \[\sum_j\lambda_j(\lambda_j - 1)\abs{a_j}^2 \le \left(\sum_j (\lambda_j - 1)\abs{a_j}^2\right)^{1 - 1/m}\left(\sum_j\lambda_j^m(\lambda_j - 1)\abs{a_j}^2\right)^{1/m}.\]
    For the second term, as \(\lambda_j \ge 1\), we have that
    \[\sum_j\lambda_j^m(\lambda_j - 1)\abs{a_j}^2 \le \sum_j\lambda_j^{2m}\abs{a_j}^2 = \norm{(L_\rho)^m f}_{L^2(\dd\mu)}^2 \le C_m.\]
    Thus, we obtain that
    \[\norm{\mcD_J f}_{L^2(\dd\mu)} \le C_{l, \tau}\norm{\mcD_J f}_{\Don}^\beta,\]
    where we choose \(m\) sufficiently large such that \(\beta < 1 - 1/m\). The general case is similar, combining this with Sobolev interpolation, as in \cite[431]{chenCalabiFlowGeodesic2014}.
\end{proof}

Let \(\alpha\) denote the {\L}ojasiewicz exponent from \Cref{thm:lojasiewicz-inv-ma}. Fix \(\alpha < \gamma < 1\), and let \(\beta = 2 - \frac{\gamma}{\alpha}\). Then
\[\dv{t}R^{1 - \gamma} = -(1 - \gamma)R^{-\gamma}\norm{\mcD_Je^{\rho_J}}_{\Don}^2 \le -C\norm{\mcD_Je^{\rho_J}}_{\Don}^\beta.\]

Combining this with \Cref{lem:inv-ma-flow-interpolation}, we obtain that for \(\tau \le a \le b < T\),
\[\int_a^b \norm{\dot J(s)}_{L^2_r(g(s))}\dd s \le C R(J(a))^{1 - \gamma}.\]
Using this, the proof of \Cref{prop:inv-ma-flow-stability} proceeds in the same way as \cite[Theorem 5.8]{chenCalabiFlowGeodesic2014}.

\section{Finite-dimensional result}

\label{sec:finite-dim-moment-map-flow}

In this section, we will prove a finite-dimensional result, which will serve as the finite-dimensional analogue of the proof in \Cref{sec:asymp-inv-ma}. As the infinite-dimensional result leads to some technical difficulties, we will first prove the finite-dimensional result.

Let \((X, J, \omega)\) be a compact K\"ahler manifold, and assume that there exists a connected compact Lie group \(G\) acting on \(X\) preserving the K\"ahler structure, with moment map \(\mu\). This induces a holomorphic action of \(G^\C\) on \((X, J)\). We fix a \(G\)-invariant inner product on \(\mfg\).

Let \(p \in \mu^{-1}(0)\), and let \(G_p\) denote the stabiliser of \(p\) under the \(G\)-action. Define \(N \subseteq T_pX\) by the \(L^2\)-orthogonal decomposition
\[T_pX = T_p(G^\C \cdot p) \oplus N.\]
Fix a \(G_p\)-equivariant holomorphic embedding \(\Phi \colon B \to X\), where \(B \subseteq N\) is a \(G_p\)-invariant neighbourhood of \(0\). Suppose in addition that \(\Phi(0) = p\) and \(\dd\Phi_0 = \id_N\). Then
\begin{align*}
    m \colon B &\to \mfg_p \\
    v &\mapsto \pr_{\mfg_p}\mu(\Phi(v))
\end{align*}
defines a moment map for the \(G_p\)-action on \((B, \Phi^*\omega)\). Moreover, \(G_p\) acts linearly on \(N\), and so we have a canonical moment map \(\mu_N \colon N \to \mfg_p\) for the \(G_p\)-action on \((N, \omega_p)\), by
\[\langle \mu_N(v), \xi\rangle = \frac{1}{2}\omega_p(L_v\xi, v).\]

Our goal will be to compare the moment map flows. Fix \(v_0 \in B\), and we let \(x_0 = \Phi(v_0)\). We define a curve \(g_\mu\) on \(G^\C\) by
\[\begin{cases}
    g_\mu^{-1}\dot g_\mu = i\mu(g_\mu^{-1} \cdot x_0) \\
    g_\mu(0) = \id_{G^\C}.
\end{cases}\]
We define \(g_m\) and \(g_N\) similarly. Observe that \(g_m, g_N \in G_p^\C \coloneqq (G_p)^\C = (G^\C)_p\).

These induce curves \(\gamma_\mu, \gamma_m\) and \(\gamma_N\) on the symmetric space \(G^\C/G\), which admits a canonical non-positively curved Riemannian metric. We let \(d\) denote the induced distance function on \(G^\C/G\).

Let
\[\mcC = \{v \in N \mid 0 \in \overline{G_p^\C \cdot v}\}\]
denote the null cone. The main result is the following.

\begin{theorem}
    \label{thm:finite-dim-moment-map-flow}
    There exists \(C > 0\) and \(\epsilon > 0\), such that for any \(v_0 \in \mcC\) with \(\abs{v_0} < \epsilon\), we have that
    \[d(\gamma_\mu(t), \gamma_N(t)) \le C\]
    for all \(t\).
\end{theorem}

This is a variant of the main result of \cite[Section 4]{chenCalabiFlowGeodesic2014}, which serves as a finite-dimensional analogue of their main results on the Calabi flow and cscK metrics. This also serves as the technical heart of the inductive proof of \cite[Theorem 1.3]{lamSemistabilityAsymptoticsGeometric2026}.

\begin{remark}
    \label{rem:finite-dim-moment-map-flow-improvements}
    The main improvements are as follows.
    \begin{enumerate}[(a)]
        \item We do not use the {\L}ojasiewicz inequality, and thus do not require a real-analyticity assumption.
        \item We do not use the Marle-Guillemin-Sternberg local normal form \cite{marleModeleDactionHamiltonienne1985,guilleminNormalFormMoment1984}.
    \end{enumerate}
    For both, the replacement is perturbations of the moment map, as in \cite[Proposition 7]{szekelyhidiKahlerRicciFlowKpolystability2010}, as well as explicit estimates for the terms involved. In the infinite-dimensional setting, proving the Marle-Guillemin-Sternberg normal form requires difficult analysis \cite[Appendix A]{chenCalabiFlowGeodesic2014} to perform Moser's trick in infinite dimensions, which we avoid in \Cref{sec:asymp-inv-ma}.
\end{remark}

\begin{lemma}
    We have that
    \begin{enumerate}[(i)]
        \item \(\dd(\mu \circ \Phi)_0 = 0\),
        \item for \(\xi \in \mfg_p\) and \(v \in B\), we have that
        \[\dd\Phi_v(L_v\xi) = L_{\Phi(v)}\xi \qqtext{and} \dd\Phi_v(iL_v\xi) = JL_{\Phi(v)}\xi.\]
    \end{enumerate}
\end{lemma}

\begin{proof}
    (i) follows from \(\dd\Phi_0 = \id_N\), and that \(N\) is a complex subspace orthogonal to \(T_p(G^\C \cdot p)\). (ii) follows from the fact that \(\Phi\) is \(G_p\)-equivariant and holomorphic, hence locally \(G_p^\C\)-equivariant.
\end{proof}

\begin{lemma}
    \label{lem:fd-moment-map-estimates}
    We have the following estimates:
    \begin{enumerate}[(i)]
        \item \(\mu(\Phi(v)) = O(\abs{v}^2)\),
        \item \(m(v) = O(\abs{v}^2)\),
        \item \(m(v) = \mu_N(v) + O(\abs{v}^3)\).
    \end{enumerate}
\end{lemma}

\begin{proof}
    (i) follows from \(\mu(p) = 0\) and \(\dd(\mu \circ \Phi)_0 = 0\). (ii) and (iii) follow from general theory of Taylor expansions of moment maps near zeroes which are fixed points, see for instance \cite[Proposition 8]{szekelyhidiKahlerRicciFlowKpolystability2010} or \cite[Proposition 3.8]{inoueModuliSpaceFano2019}.
\end{proof}

Next, we define \(\mfm \subseteq \mfg\) to be the \(L^2\)-orthogonal complement of \(\mfg_p\). Following Sz\'ekelyhidi \cite{szekelyhidiKahlerRicciFlowKpolystability2010}, we define a perturbation of the embedding as follows.

\begin{lemma}
    \label{lem:perturb-embedding}
    Up to shrinking \(B\), there exists a smooth map \(\sigma \colon B \to \mfm\) with
    \[\sigma(0) = 0,\quad \dd\sigma_0 = 0,\quad \abs{\sigma(v)} \le C\abs{v}^2 \qqtext{and} \abs{\dd\sigma_v(w)} \le C\abs{v}\abs{w},\]
    such that if we define \(a(v) = \exp(i\sigma(v))\), then
    \[\pr_\mfm\mu(a(v) \cdot \Phi(v)) = 0.\]
    Moreover, we have
    \[\mu(a(v) \cdot \Phi(v)) = m(v) + O(\abs{v}^3) = \mu_N(v) + O(\abs{v}^3).\]
\end{lemma}

\begin{proof}
    Let \(F \colon B \times \mfm \to \mfm\) be defined by
    \[F(v, \xi) = \pr_\mfm\mu(\exp(i\xi) \cdot \Phi(v)).\]
    Then \(F(0, 0) = 0\). For \(\xi, \eta \in \mfm\), we have that
    \[\langle \dd_\mfm F_{0, 0}(\xi), \eta\rangle = \langle\dd\mu_p(JL_p\xi), \eta\rangle = \omega_p(L_p\eta, JL_p\xi) = g_p(L_p\xi, L_p\eta).\]
    The kernel of \(L_p \colon \mfg \to T_pX\) is \(\mfg_p\), and so the above expression is positive definite, and so \(\dd_\mfm F_{0, 0}\) is an isomorphism. Thus, there exists \(\sigma \colon B \to \mfm\) with the required properties. It remains to prove the final estimate.

    Let \(R(v, \xi) = \pr_{\mfg_p}\mu(\exp(i\xi) \cdot \Phi(v))\). We would like to show \(R(v, \sigma(v)) = R(v, 0) + O(\abs{v}^3)\). First, note that \(R(0, 0) = 0\), and as \(L_p\eta = 0\) for all \(\eta \in \mfg_p\), we have that \(\dd_\mfm R_{0, 0} = 0\). Thus, by smoothness, \(\dd_\mfm R_{v, \xi} = O(\abs{v} + \abs{\xi})\). Integrating along the radial segment, we obtain
    \[\abs{R(v, \sigma(v)) - R(v, 0)} \le \int_0^1\abs{\dd_\mfm R_{v, s\sigma(v)}(\sigma(v))}\dd s = O(\abs{v}^3).\]
\end{proof}

Next, we prove a lower bound on the moment map \(\mu_N\) on the null cone \(\mcC\).

\begin{lemma}
    \label{lem:muN-quadratic}
    There exists \(C > 0\), such that for all \(v \in \mcC\),
    \[\abs{\mu_N(v)} \ge C\abs{v}^2.\]
\end{lemma}

\begin{proof}
    We recall that \(\mu_\P([v]) = \mu_N(v)/\abs{v}^2\) is a moment map for the \(G_p\)-action on \(\P(N)\). The null cone \(\mcC\) corresponds to the unstable locus, and the result then follows from general theory on stratifications of the null cone in GIT and the relationship to moment maps, as proven by Kirwan \cite{kirwanCohomologyQuotientsSymplectic1984} and Ness \cite{nessStratificationNullCone1984}.
\end{proof}

Using the above, we may now prove an estimate for the moment map flow defined by \(\mu_N\).

\begin{lemma}
    \label{lem:muN-flow-estimate}
    For \(v_0 \in \mcC\) sufficiently small, the flow \(v_N(t)\) starting at \(v_0\) corresponding to \(\mu_N\) remains in \(B\), and satisfies the estimate \(\abs{v_N(t)} \le C(1 + t)^{-1/2}\). Moreover, we have that \(\abs{\dot v_N(t)} \le C\abs{v_N(t)}^3\).
\end{lemma}

Here, \(\abs{\cdot}\) denotes the norm on \(N\) induced by the K\"ahler metric \(g_p\).

\begin{proof}
    We recall that
    \[\dot v_N(t) = -JL_{v_N(t)}\mu_N(v_N(t)).\]
    Thus,
    \begin{align*}
        \dv{t}\abs{v_N}^2 &= 2\langle v_N, \dot v_N\rangle \\
        &= -2\langle v_N, JL_{v_N}\mu_N(v_N)\rangle \\
        &= 2\omega_p(v_N, L_{v_N}\mu_N(v_N)) \\
        &= -4\langle \mu_N(v_N), \mu_N(v_N)\rangle \\
        &\le -C\abs{v_N}^4,
    \end{align*}
    and the estimate on \(\abs{v_N(t)}\) follows from integrating this differential inequality. The estimate for \(\abs{\dot v_N}\) follows from the fact that \(\abs{\mu_N(v)} \le C\abs{v}^2\).
\end{proof}

A standard result for gradient flows of convex functions, is the following.

\begin{lemma}
    \label{lem:npc-gradient-flow-estimate}
    Let \((M, g)\) be a complete Riemannian manifold with non-positive sectional curvature. Let \(\Psi \colon M \to \R\) be convex along geodesics. Suppose \(\dot\alpha = -\nabla\Psi(\alpha)\) is a gradient flow of \(\Psi\), and let \(\beta\) be any curve in \(M\). We define the vector field \(E(t)\) along \(\beta(t)\) by
    \[E(t) = \dot\beta(t) + \nabla \Psi(\beta(t)).\]
    Then
    \[d(\alpha(t), \beta(t)) \le d(\alpha(0), \beta(0)) + \int_0^t \abs{E(s)} \dd s.\]
\end{lemma}

We will apply this to our setting, where \(M = G^\C/G\) and \(\Psi = \Psi_x\) is the Kempf-Ness functional for the \(G\)-action on \(X\), at the point \(x = \Phi(v_0)\). The Kempf-Ness functional is convex along geodesics, and the gradient flow of \(\Psi_x\) is given by the moment map flow.

\begin{lemma}
    \label{lem:perturb-moment-map-flow}
    Let \(a_t = a(v_N(t)) = \exp(i\sigma(v_N(t)))\), and let \(b(t) = g_N(t)a_t^{-1}\). Set \(\gamma_b(t) = b(t)G\). Define the vector field \(E(t)\) by
    \[E(t) = \dot\gamma_b(t) + \nabla\Psi_x(\gamma_b(t)).\]
    Then \(\abs{E(t)} \le C\abs{v_N(t)}^3\), and
    \[d(\gamma_N(t), \gamma_b(t)) = \abs{\sigma(v_N(t))} \le C\abs{v_N(t)}^2.\]
\end{lemma}

\begin{proof}
    Since \(g_N(t)^{-1} \cdot x = \Phi(v_N(t))\), we have that \(b(t)^{-1} \cdot x = a_t \cdot \Phi(v_N(t))\). Moreover,
    \[b^{-1}\dot b = i\Ad_{a_t}(\mu_N(v_N(t))) - \dot a_t a_t^{-1}.\]
    Thus,
    \begin{align*}
        E(t) &= \pr_{i\mfg}(b^{-1}\dot b) - i\mu(b^{-1}\cdot x) \\
        &= \pr_{i\mfg}\left(i\left(\Ad_{a_t} - 1\right)(\mu_N(v_N(t))) - \dot a_t a_t^{-1}\right) - i\left(\mu(b^{-1}\cdot x) - \mu_N(v_N(t))\right).
    \end{align*}
    We may estimate each term separately. First,
    \[\abs{\dot a_ta_t^{-1}} \le C\abs{\dd\sigma_v(\dot v)} \le C\abs{v}^4.\]
    Next,
    \[\abs{(\Ad_{a_t} - 1)(\mu_N(v_N(t)))} \le \abs{\Ad_{a_t} - 1}\abs{\mu_N(v_N(t))} \le C\abs{\sigma(v_N(t))}\abs{\mu_N(v_N(t))} \le C\abs{v_N(t)}^4.\]
    Finally, by \Cref{lem:perturb-embedding}, we have that
    \[\abs{\mu(b^{-1}\cdot x) - \mu_N(v_N(t))} \le C\abs{v_N(t)}^3.\]
    Combining these estimates, we obtain the required estimate for \(\abs{E(t)}\). The final estimate follows from
    \[d(\gamma_N(t), \gamma_b(t)) = d(G, a_t^{-1}G) = \abs{\sigma(v_N(t))} \le C\abs{v_N(t)}^2.\]
\end{proof}

We may now prove \Cref{thm:finite-dim-moment-map-flow}.

\begin{proof}
    [Proof of \Cref{thm:finite-dim-moment-map-flow}]

    Combining \Cref{lem:npc-gradient-flow-estimate,lem:perturb-moment-map-flow}, we have that
    \begin{align*}
        d(\gamma_N(t), \gamma_\mu(t)) &\le d(\gamma_N(t), \gamma_b(t)) + d(\gamma_b(t), \gamma_\mu(t)) \\
        &\le C\abs{v_N(t)}^2 + d(\gamma_b(0), \gamma_\mu(0)) + \int_0^t\abs{E(s)}\dd s \\
        &\le C.
    \end{align*}
\end{proof}

\section{Asymptotics of the inverse Monge-Amp\`ere flow}

\label{sec:asymp-inv-ma}

Let \((X, J_0, \omega)\) be a K\"ahler-Einstein Fano manifold. By \Cref{thm:inv-ma-flow-stability}, the inverse Monge-Amp\`ere flow \(J(t)\) starting at \(J\) converges to some \(J_\infty\), which we may assume to be smooth. Let \(G_\infty\) denote the stabiliser of \(J_\infty\), under the action of \(\mcG\), and let \(G_\infty^\C\) denote its complexification. For brevity, we write \(X_\infty = (X, J_\infty)\).

In \cite{chenCalabiFlowGeodesic2014}, Chen-Sun defined a locally isometric embedding \(F \colon W \to \mcH\), where
\[W = \{gG_\infty \in G_\infty^\C/G_\infty \mid g \cdot v \in B\},\]
where \(B\) is the Kuranishi ball. In particular, \(F\) is totally geodesic.

In this section, we will prove the following result.

\begin{theorem}
    \label{thm:inv-ma-flow-asymptotics}
    Let \((X, J, \omega)\) be a small deformation of \((X, J_0, \omega)\). Let \(\phi(t)\) denote the inverse Monge-Amp\`ere flow on \((X, J, \omega)\). Then there exist \(\xi_1, \dots, \xi_k \in \mfg_\infty\) and \(C > 0\), such that
    \[d(\phi(t), F(\exp(i\log(t)\xi_1 + i\log\log(t)\xi_2 + \cdots + i\log\cdots\log(t)\xi_k))) \le C.\]
\end{theorem}

The strategy of the proof is similar to that of \cite[Theorem 1.2]{lamSemistabilityAsymptoticsGeometric2026}, though we will use the simplifications as described in \Cref{sec:finite-dim-moment-map-flow}.

Up to a gauge transformation, we may assume that \(J = \Phi(v_0)\) for some \(v_0 \in H^1(X_\infty, T^{1, 0}X_\infty)\) sufficiently small. We may then define a finite-dimensional flow, using the moment map \(\mu_N\) associated to the linear symplectic form \((\Phi^*\Omega)_0\), and obtain a curve \(\phi_N(t) \in G_\infty^\C/G_\infty\). Then \Cref{thm:inv-ma-flow-asymptotics} follows from the following theorems.

\begin{theorem}
    [{\cite[Theorem 1.4]{lamSemistabilityAsymptoticsGeometric2026}}]

    There exist \(\xi_1, \dots, \xi_k \in \mfg_\infty\) which pairwise commute, such that
    \[d(\phi_N(t), \exp(i\log(t)\xi_1 + i\log\log(t)\xi_2 + \cdots + i\log\cdots\log(t)\xi_k)) \le C.\]
\end{theorem}

This is a general result about moment map flows in finite-dimensions.

\begin{theorem}
    \label{thm:inv-ma-flow-finite-dim-comparison}
    There exists a constant \(C > 0\), such that
    \[d(\phi(t), F(\phi_N(t))) \le C\]
    for all \(t\).
\end{theorem}

To prove \Cref{thm:inv-ma-flow-finite-dim-comparison}, we will follow the strategy developed in \Cref{sec:finite-dim-moment-map-flow}. First, we recall from \Cref{thm:kuranishi} that the Kuranishi map is \(G_\infty\)-equivariant. We define the null cone
\[\mcC = \{v \in H^1(X_\infty, T^{1, 0}X_\infty) \mid 0 \in \overline{G_\infty^\C \cdot v}\}.\]
Following the same argument as \cite[435]{chenCalabiFlowGeodesic2014}, we may assume that \(J = \Phi(v)\) for some \(v \in \mcC\) sufficiently small.

We recall that the moment map \(\mu\) for the \(\mcG\)-action on \((\mcJint, \Omega)\) is given by
\[\mu(J) = \frac{1}{V}(e^{\rho_J} - 1).\]
We define the reduced moment map \(m \colon B \to \mfg_\infty\) by
\[m(v) = \pr_{\mfg_\infty}\mu(\Phi(v)),\]
and the linear moment map \(\mu_N\) on \(H^1(X_\infty, T^{1, 0}X_\infty)\) to be the one given by the linear symplectic form \((\Phi^*\Omega)_0\).

The same proof as \Cref{lem:fd-moment-map-estimates} implies the following result.

\begin{lemma}
    We have the following estimates:
    \begin{enumerate}[(i)]
        \item \(\mu(\Phi(v)) = O(\abs{v}^2)\),
        \item \(m(v) = O(\abs{v}^2)\),
        \item \(m(v) = \mu_N(v) + O(\abs{v}^3)\).
    \end{enumerate}
\end{lemma}

Next, we let \(\mfm\) denote the \(L^2\)-orthogonal complement of the finite-dimensional subspace \(\mfg_\infty = \ker(\mcD)\) in \(C^\infty_0(X, \R)\). We let \(\mfm_k\) denote the \(L^2_k\)-completion of \(\mfm\), and we assume that \(k\) is sufficiently large. As in \Cref{lem:perturb-embedding}, we would like to perturb the embedding \(\Phi\) so that the moment map \(\mu\) takes values in \(\mfg_\infty\). As in \Cref{sec:lojasiewicz}, we do this by including a K\"ahler potential.

We define a map \(\mcM \colon B \times \mfm_{k+2} \to L^2_k(X, \R)\) by
\[\mcM(v, \phi) = \frac{1}{V}(e^{\rho_{J_v, \Omega_{v, \phi}}} - 1),\]
where \(J_v = \Phi(v)\) and \(\Omega_{v, \phi} = \Omega + i\del_v\delbar_v\phi\).

\begin{lemma}
    Up to shrinking \(B\), there exists a smooth map \(\sigma \colon B \to \mfm_{k+2}\), with
    \[\sigma(0) = 0,\quad \dd\sigma_0 = 0,\quad \norm{\sigma(v)}_{L^2_{k+2}} \le C\abs{v}^2 \qqtext{and} \norm{\dd\sigma_v(w)}_{L^2_{k+1}} \le C\abs{v}\abs{w},\]
    such that
    \[\pr_\mfm \mcM(v, \sigma(v)) = 0.\]
    Moreover, we have that
    \[\mcM(v, \sigma(v)) = m(v) + O(\abs{v}^3) = \mu_N(v) + O(\abs{v}^3).\]
\end{lemma}

\begin{proof}
    We define \(F \colon B \times \mfm_{k+2} \to \mfm_k\) by
    \[F(v, \phi) = \pr_\mfm \mcM(v, \phi).\]
    Then \(F(0, 0) = 0\), and the linearisation \(\dd_\mfm F_{0, 0}\) is the operator \(\frac{1}{V}(\Delta - 1)\), which is an isomorphism \(\mfm_{k+2} \to \mfm_k\). Thus, by the implicit function theorem, there exists a smooth map \(\sigma \colon B \to \mfm_{k+2}\) with the required properties. The remainder of the proof is identical to that of \Cref{lem:perturb-embedding}.
\end{proof}

In fact, by elliptic regularity, each \(\sigma(v)\) is smooth. \Cref{lem:muN-quadratic} and \Cref{lem:muN-flow-estimate} hold in this setting. Thus, the next result we need is the analogue of \Cref{lem:npc-gradient-flow-estimate}.

\begin{theorem}
    \label{thm:inv-ma-flow-comparison}
    Let \(\phi(t)\) denote the inverse Monge-Amp\`ere flow, and let \(\psi(t)\) denote any curve in \(\mcH\). Define the vector field \(E(t)\) along \(\psi(t)\) by
    \[E(t) = \dot\psi(t) + e^{\rho_{\psi(t)}} - 1.\]
    Then there exists \(C > 0\), such that
    \[d(\phi(t), \psi(t)) \le d(\phi(0), \psi(0)) + C\int_0^t\norm{E(s)}_{L^2(\omega_{\psi(s)})}\dd s.\]
\end{theorem}

The proof closely follows the finite-dimensional setting, as well as Calabi-Chen \cite{calabiSpaceKahlerMetrics2002}, where they prove that the Calabi flow is distance non-increasing in the Mabuchi metric, and the key input is the convexity of the Mabuchi functional. In our setting, the inverse Monge-Amp\`ere flow is the gradient flow of the Ding functional, and convexity of the Ding functional was proved by Berndtsson \cite{berndtssonPositivityDirectImage2009,berndtssonBrunnMinkowskiTypeInequality2015}. We also refer to \cite[Appendix C]{bermanKahlerEinsteinMetricsKahlerRicci2019} for further discussions.

Recall that for a path \(\sigma(t) \in \mcH\), for \(t \in [0, 1]\), the length of the path is given by
\[\int_0^1\norm{\pdv{\sigma}{t}}_{\sigma(t)}\dd t = \int_0^1\left(\int_X\left(\pdv{\sigma}{t}\right)^2\omega_{\sigma(t)}^n\right)^{1/2}\dd t.\]

\begin{theorem}
    [{\cite{chenSpaceKahlerMetrics2000,calabiSpaceKahlerMetrics2002}}]
    \label{thm:chen-derivative-distance}

    Let \(\alpha(s), \beta(s)\) be smooth curves in \(\mcH\), and let \(L(s) = d(\alpha(s), \beta(s))\) denote the geodesic distance between \(\alpha(s)\) and \(\beta(s)\). Then
    \[\dv{L}{s}\bigg\vert_{s = 0} = \left\langle\pdv{\sigma}{t}\bigg\vert_{t=1}, \pdv{\beta}{s}\bigg\vert_{s=0}\right\rangle_{\beta(0)}\norm{\pdv{\sigma}{t}}^{-1} - \left\langle \pdv{\sigma}{t}\bigg\vert_{t=0}, \pdv{\alpha}{s}\bigg\vert_{s=0}\right\rangle_{\alpha(0)}\norm{\pdv{\sigma}{t}}^{-1},\]
    where \(\sigma(t)\) is the \(C^{1, 1}\) geodesic connecting \(\alpha(0)\) and \(\beta(0)\).
\end{theorem}

\begin{proof}
    [Proof of \Cref{thm:inv-ma-flow-comparison}]
    Let \(\mcD(\phi)\) denote the Ding functional. By construction of the inverse Monge-Amp\`ere flow, we have that for any curve \(\eta(t)\) in \(\mcH\),
    \[\dv{(\mcD \circ \eta)}{t} = \frac{1}{V}\int_X\pdv{\eta}{t} \cdot (e^{\rho_\eta} - 1)\omega_\eta^n = \frac{1}{V}\left\langle\pdv{\eta}{t}, e^{\rho_\eta} - 1\right\rangle_{\eta(t)}.\]
    By convexity of the Ding functional, if \(\sigma(t)\) is a \(C^{1, 1}\)-geodesic, then we have that
    \begin{equation}
        \label{eq:ding-convexity}
        \frac{1}{V}\left\langle\pdv{\sigma}{t}\bigg\vert_{t=1}, e^{\rho_{\sigma(1)}} - 1\right\rangle_{\sigma(1)} = \dv{(\mcD \circ \sigma)}{t}\bigg\vert_{t=1} \ge \dv{(\mcD \circ \sigma)}{t}\bigg\vert_{t=0} = \frac{1}{V}\left\langle\pdv{\sigma}{t}\bigg\vert_{t=0}, e^{\rho_{\sigma(0)}} - 1\right\rangle_{\sigma(0)}.
    \end{equation}
    
    Applying \Cref{thm:chen-derivative-distance} to the curves \(\alpha(s) = \phi(s)\) and \(\beta(s) = \psi(s)\), we have that
    \begin{align*}
        \dv{L}{s}\bigg\vert_{s = 0} &= -\left\langle\pdv{\sigma}{t}\bigg\vert_{t=1}, e^{\rho_{\sigma(1)}} - 1\right\rangle_{\sigma(1)}\norm{\pdv{\sigma}{t}}^{-1} + \left\langle \pdv{\sigma}{t}\bigg\vert_{t=0}, e^{\rho_{\sigma(0)}} - 1\right\rangle_{\sigma(0)}\norm{\pdv{\sigma}{t}}^{-1} \\
        &\quad + \left\langle\pdv{\sigma}{t}\bigg\vert_{t=1}, E(0)\right\rangle_{\sigma(1)}\norm{\pdv{\sigma}{t}}^{-1} \\
        &\le \left\langle\pdv{\sigma}{t}\bigg\vert_{t=1}, E(0)\right\rangle_{\sigma(1)}\norm{\pdv{\sigma}{t}}^{-1} \\
        &\le \norm{E(0)}_{\beta(0)}.
    \end{align*}
    We note that this holds for all \(s\), and so integrating gives the result.
\end{proof}

To prove the analogue of \Cref{lem:perturb-moment-map-flow}, we will first recall Chen-Sun's construction of an embedding \(F \colon W \to \mcH\) \cite[436]{chenCalabiFlowGeodesic2014}. For \(gG_\infty \in W\), choose a path \(g(t) \in G_\infty^\C\) with \(g(0) = 1\) and \(g(1) = g\), such that \(g(t)G_\infty \in W\) for all \(t\). Let \(v(t) = g(t)^{-1} \cdot v_0\), and let \(J(t) = \Phi(v(t))\). We write
\[g^{-1}\pdv{g}{t} = \xi(t) + i\eta(t) \in \mfg_\infty \oplus i\mfg_\infty.\]
Then \(J(t)\) is integrable for all \(t\), and
\[\dv{t}J(t) = -\mcD_{J(t)}\xi(t) - J(t)\mcD_{J(t)}\eta(t).\]
Choose an isotopy \(f_t\) of Hamiltonian diffeomorphisms, such that \(\dv{t}f_t = X_{\xi(t)} \circ f_t\). Then \(\widetilde J(t) = f_t^*J(t)\) satisfies
\[\dv{t}\widetilde J(t) = - \widetilde{J}(t)\mcD_{\widetilde J(t)}\widetilde\eta(t),\]
where \(\widetilde\eta(t) = f_t^*\eta(t)\). Now choose an isotopy \(h_t\) of diffeomorphisms, with \(\dv{t}h_t = -\nabla_{\widetilde J(t)}\widetilde{\eta}(t) \circ h_t\), then \(h_t^*\widetilde J(t) = J\) and \(h_t^*\omega = \omega_t = \omega + i\del\delbar\phi(t)\). We normalise \(\phi(t)\) by requiring that \(\phi(0) = 0\) and \(\int_X\dot\phi(t)\omega_{\phi(t)}^n = 0\). We define \(F(gG_\infty) = \phi(1)\). This is independent of the choice of path \(g(t)\), and defines a locally isometric embedding \(F \colon W \to \mcH\) \cite[436-437]{chenCalabiFlowGeodesic2014}.

In our setting, we have a canonical choice of path \(g(t)\), given by the moment map flow, where \(\xi_t = 0\) and \(\eta_t = \frac{V}{2}\mu_N(v(t))\). Thus, we may choose \(f_t = \id\), and we define a vector field \(Y_t = -\nabla_{J(t)}\eta_t\). Let \(h_t\) be the isotopy generated by \(Y_t\), and let \(\beta_t\) denote the corresponding path of K\"ahler potentials, i.e.
\[h_t^*\omega = \omega + i\del\delbar\beta_t.\]

\begin{lemma}
    We have that
    \[\dot\beta_t = -2h_t^*\eta_t.\]
\end{lemma}

\begin{proof}
    Since \(Y_t = -\nabla_{J(t)}\eta_t\), we have that \(\iota_{Y_t}\omega = \dd\eta_t \circ J(t)\). Thus, by Cartan's formula, we have that
    \[i\del\delbar\dot\beta_t = \dv{t}h_t^*\omega = h_t^*\dd(\dd\eta_t \circ J(t)) = -2i\del\delbar(h_t^*\eta_t).\]
    The constant is fixed by the normalisation condition.
\end{proof}

We may now define the perturbed K\"ahler potential \(\psi_t\) along the flow, which will be used to compare the inverse Monge-Amp\`ere flow with the finite-dimensional moment map flow.

\begin{lemma}
    Let \(\sigma_t = \sigma(v(t))\), and define
    \[\psi_t = \beta_t + h_t^*\sigma_t.\]
    Up to shrinking \(B\), \(\psi_t\) is a K\"ahler potential for \(J\) for all \(t\), and
    \[\omega_{\psi_t} = h_t^*(\omega + i\del_t\delbar_t\sigma_t) = h_t^*\Omega_{v(t), \sigma_t}.\]
    Moreover, we have that
    \[d(\beta_t, \psi_t) \le C\abs{v(t)}^2.\]
\end{lemma}

\begin{proof}
    The only thing which needs proving is the distance estimate, where we note that the path \(\beta_t + sh_t^*\sigma_t\) for \(s \in [0, 1]\) is a path of K\"ahler potentials, with length bounded above by \(C\abs{v(t)}^2\).
\end{proof}

The analogue of \Cref{lem:perturb-moment-map-flow} is proved in the following lemma.

\begin{lemma}
    Let
    \[E(t) = \dot\psi(t) - (1 - e^{\rho_{\psi(t)}}).\]
    Then we have that \(E(t) = h_t^*E_N(t)\), where
    \[E_N(t) = -V\mu_N(v(t)) + V\mcM(v(t), \sigma_t) + \dd\sigma_v(\dot v) + Y_t\sigma_t.\]
    In particular, we have the estimate
    \[\norm{E(t)}_{L^2(\omega_{\psi(t)})} \le C\abs{v(t)}^3.\]
\end{lemma}

\begin{proof}
    We have that
    \[\dot\psi_t = h_t^*(-2\eta_t + \dd\sigma_v(\dot v) + Y_t\sigma_t) = h_t^*(-V\mu_N(v) + \dd\sigma_v(\dot v) + Y_t\sigma_t).\]
    Similarly, diffeomorphism invariance of the Ricci potential gives
    \[e^{\rho_{\psi_t}} - 1 = Vh_t^*\mcM(v(t), \sigma_t).\]
    This shows \(E(t) = h_t^*E_N(t)\). We observe that as \(\eta_t = \frac{V}{2}\mu_N(v(t))\) lies in a finite-dimensional subspace of \(C^\infty(X, \R)\), we have uniform in \(t\) estimates for all spatial derivatives. Similarly, we have estimates for \(Y_t\), \(h_t\) and the Riemannian metrics. The estimate for \(E(t)\) then follows from the estimate for \(E_N(t)\), which in turn follows from estimates for \(\mcM - \mu_N\), \(\dd\sigma_v\) and \(Y_t\).
\end{proof}

With this in mind, \Cref{thm:inv-ma-flow-finite-dim-comparison} follows from the same proof as \Cref{thm:finite-dim-moment-map-flow}.

\section{Asymptotics of the K\"ahler-Ricci flow}

\label{sec:asymp-kr-flow}

We recall that the K\"ahler-Ricci flow, in terms of the K\"ahler potential, is given by
\[\dv{\psi}{t} = -\rho_\psi.\]
As in the previous section, we may instead consider the K\"ahler-Ricci flow as a flow on complex structures \(J(t)\), which converges in \(C^\infty\) to some \(J_\infty^{\mathrm{KRF}}\). We let \(G_\infty^{\mathrm{KRF}}\) denote the group of Hamiltonian isometries of \((X, J_\infty^{\mathrm{KRF}}, \omega)\). We let \(\mfg_\infty^{\mathrm{KRF}}\) denote the Lie algebra of \(G_\infty^{\mathrm{KRF}}\). Similarly, we let \(G_\infty^{\mathrm{MA}^{-1}}\) denote the group of Hamiltonian isometries of \((X, J_\infty^{\mathrm{MA}^{-1}}, \omega)\), where \(J_\infty^{\mathrm{MA}^{-1}}\) is the limit under the inverse Monge-Amp\`ere flow, and let \(\mfg_\infty^{\mathrm{MA}^{-1}}\) denote its Lie algebra.

By Chen-Sun \cite[Theorem 1.3]{chenCalabiFlowGeodesic2014}, there exists a symplectomorphism \(\sigma\) of \((X, \omega)\), such that \(\sigma^*J_\infty^{\mathrm{KRF}} = J_\infty^{\mathrm{MA}^{-1}}\). In particular, \(G_\infty^{\mathrm{MA}^{-1}} = \sigma^{-1} G_\infty^{\mathrm{KRF}}\sigma\), and on the level of Lie algebras, thought of as Hamiltonian functions, we have that \(\mfg_\infty^{\mathrm{MA}^{-1}} = \sigma^*\mfg_\infty^{\mathrm{KRF}}\).

The main result of this section is the following.

\begin{theorem}
    \label{thm:kr-flow-asymptotics}
    Let \((X, J_0, \omega)\) be a K\"ahler-Einstein Fano manifold. Let \((X, J, \omega)\) be a small deformation of \((X, J_0, \omega)\). Let \(\psi(t)\) denote the K\"ahler-Ricci flow on \((X, J, \omega)\). Then there exist \(v_1, \dots, v_k \in \mfg_\infty^{\mathrm{MA}^{-1}} = \sigma^*\mfg_\infty^{\mathrm{KRF}}\) and \(C > 0\), such that
    \[d(\psi(t), F(\exp(i\log(t)v_1 + i\log\log(t)v_2 + \cdots + i\log\cdots\log(t)v_k))) \le C.\]
\end{theorem}

As in \Cref{sec:asymp-inv-ma}, \(F \colon W \to \mcH\) is a locally isometric embedding of a neighbourhood \(W\) of the identity in \(G_\infty^{\mathrm{MA}^{-1}, \C}/G_\infty^{\mathrm{MA}^{-1}}\) into \(\mcH\), constructed by Chen-Sun \cite[436]{chenCalabiFlowGeodesic2014}.

It was observed by Collins-Hisamoto-Takahashi \cite[55]{collinsInverseMongeAmpereFlow2022} that when \(\rho\) is small, the normalised K\"ahler-Ricci flow and the inverse Monge-Amp\`ere flow are formally similar. We make their observation precise, as follows.

\begin{theorem}
    \label{thm:inv-ma-kr-flow-comparison}
    Let \((X, J, \omega)\) be a K-semistable Fano manifold. Let \(\phi(t)\) and \(\psi(t)\) denote the inverse Monge-Amp\`ere flow and the K\"ahler-Ricci flow, respectively. Then there exists \(C > 0\), such that
    \[d(\phi(t), \psi(t)) \le C\]
    for all \(t\).
\end{theorem}

From this, \Cref{thm:kr-flow-asymptotics} follows from \Cref{thm:inv-ma-flow-asymptotics}.

First, in \Cref{subsec:convergence-krf} we will recall the convergence theory of the K\"ahler-Ricci flow, and explain how \Cref{thm:intro-krf} follows from \Cref{thm:kr-flow-asymptotics}. Then in \Cref{subsec:distance-bound}, we will prove \Cref{thm:inv-ma-kr-flow-comparison}.

\subsection{Convergence of the K\"ahler-Ricci flow}

\label{subsec:convergence-krf}

We first recall part of the convergence theory of the K\"ahler-Ricci flow on Fano manifolds, following Chen-Wang \cite{chenSpaceRicciFlows2020}.

Let \((X, J, \omega)\) be a K-semistable Fano manifold, with smooth K-polystable degeneration \((X, J_\infty)\). Let \(\omega_\infty \in 2\pi c_1(X, J_\infty)\) be a K\"ahler-Einstein metric. Then by \cite[Theorem 1.6]{chenSpaceRicciFlows2020}, for any sequence \(t_i \to \infty\), up to passing to a subsequence, there exists diffeomorphisms \(\varphi_i \colon X \to X\), such that
\begin{align*}
    \varphi_i^*J &\to J_\infty \quad \text{in } C^\infty, \\
    \varphi_i^*\omega(t_i) &\to \omega_\infty \quad \text{in } C^\infty.
\end{align*}

As \(\varphi_i^*\omega(t_i)\) and \(\omega_\infty\) define classes in \(H^2(X; 2\pi\Z)\), we have that \([\varphi_i^*\omega(t_i)] = [\omega_\infty]\) for \(i\) sufficiently large. Up to composition with a Moser isotopy, we may thus assume that \(\varphi_i^*\omega(t_i) = \omega_\infty\) for all \(i\). Fixing \(i\) sufficiently large, we may assume that \(\varphi_i^*J\) lies in the \(C^{k, \lambda}\)-neighbourhood \(\mcU\) of \(J_0\), as constructed in \Cref{thm:inv-ma-flow-stability}.

Thus, we may apply \Cref{thm:kr-flow-asymptotics} to the K\"ahler-Ricci flow \(\widehat\psi(s)\) starting on \((X, \varphi_i^*J, \omega_\infty)\). Set \(f = \varphi_i^{-1}\). Then we have that \(\psi(t_i + s) = f^*\widehat\psi(s)\) and \(f^*\omega_\infty = \omega(t_i)\).

\subsection{Distance bound}

\label{subsec:distance-bound}

The proof of \Cref{thm:inv-ma-kr-flow-comparison} is as follows. Let \(r(x) = -x - (1 - e^x)\), so that the K\"ahler-Ricci flow may be written as
\[\dv{\psi}{t} = 1 - e^{\rho_\psi} + r(\rho_\psi).\]
Thus, by \Cref{thm:inv-ma-flow-comparison}, we obtain the following result.

\begin{proposition}
    \label{prop:inv-ma-kr-flow-comparison}
    Let \(\phi(t)\) and \(\psi(t)\) denote the inverse Monge-Amp\`ere flow and the K\"ahler-Ricci flow, respectively. Then
    \[d(\phi(t), \psi(t)) \le d(\phi(0), \psi(0)) + \int_0^t\norm{r(\rho_\psi)}_{L^2(\omega_\psi)}\dd s.\]
\end{proposition}

In particular, this does not use the K-semistability assumption. The semistability allows us to bound the integral on the right-hand side, as follows.

\begin{proposition}
    \label{prop:kr-flow-rho-estimate}
    
    Let \(\psi(t)\) denote the K\"ahler-Ricci flow on a K-semistable Fano manifold. Then there exists \(C > 0\), such that
    \[\int_0^t\norm{r(\rho_\psi)}_{L^2(\omega_\psi)}\dd s \le C\]
    for all \(t\).
\end{proposition}

In fact, we will use the result due to Chi Li \cite[Theorem 1.5]{liYauTianDonaldsonCorrespondenceKsemistable2017}, Tian \cite{tianKahlerEinsteinMetricsPositive1997} and Paul-Tian \cite{paulCMStabilityGeneralized2009} that K-semistability is equivalent to a lower bound on the Ding functional.

We observe that \Cref{thm:inv-ma-kr-flow-comparison} follows immediately from \Cref{prop:inv-ma-kr-flow-comparison,prop:kr-flow-rho-estimate}. 

\begin{remark}
    The approach taken by Donaldson \cite{donaldsonDingFunctionalBerndtsson2017} and Lee-Sturm-Wang \cite{leeMomentMapConvex2025} is to observe that the K\"ahler-Ricci flow may be written as
    \[\dv{\psi}{t} = -\rho_\psi = -f(\mu),\]
    where \(f(\mu) = \log(1 + V\mu)\). We expect that an analogous argument should hold for convex functions \(f\) of the moment map near a zero.
\end{remark}

We will now prove \Cref{prop:kr-flow-rho-estimate}.
The first ingredient is a bound on the Ricci potential along the K\"ahler-Ricci flow, due to Perelman.

\begin{theorem}
    [Perelman, {\cite{sesumBoundingScalarCurvature2008}}] There exists a constant \(C_{\text{Per}}\) such that
    \[\norm{\rho_{\psi(t)}}_{C^1(g_{\psi(t)})} \le C_{\text{Per}}\]
    for all \(t\).
\end{theorem}

Recall we defined \(r(x) = -x - (1 - e^x)\). Perelman's estimate allows us to obtain the following bound.

\begin{lemma}
    There exists a constant \(C > 0\), depending only on \(C_{\text{Per}}\), such that
    \[\abs{r(\rho_{\psi(t)})} \le C\cdot \rho_{\psi(t)}^2.\]
\end{lemma}

\begin{proof}
    This follows from Taylor's theorem with remainder applied to the function \(r(x) = -x - (1 - e^x)\), with \(C = \frac{1}{2}e^{C_{\text{Per}}}\).
\end{proof}

Integrating over \(X\), we thus obtain the following inequality.
\begin{equation}
    \label{eq:ricci-potential-r-bound}
    \norm{r(\rho_\psi(t))}_{\psi(t)}^2 \le C\norm{\rho_{\psi(t)}}_{L^4(\omega_{\psi(t)})}^4 \le C\norm{\rho_{\psi(t)}}_{C^0}^2\norm{\rho_{\psi(t)}}_{\psi(t)}^2.
\end{equation}

We will first work on the \(C^0\)-term, for which we will use the smoothing properties of the K\"ahler-Ricci flow. We recall the \emph{\(H\)-functional} for a K\"ahler potential \(\psi\) is defined by
\[H(\psi) = \frac{1}{V}\int_X\rho_\psi e^{\rho_\psi}\omega_\psi^n.\]
As far as we can tell, this first appeared in the literature as the difference between the Mabuchi and Ding functionals \cite{dingGeneralizedMoserTrudingerInequality1992}. It was observed that \(H\) is nonnegative, and is zero if and only if \(\omega_\psi\) is K\"ahler-Einstein. Moreover, the \(H\)-functional is non-increasing along the K\"ahler-Ricci flow \cite{phongKahlerRicciFlowOperator2009,paliCharacterizationEinsteinFanoManifolds2008,heKahlerRicciSolitonHfunctional2016,donaldsonDingFunctionalBerndtsson2017}. Finally, in \cite{dervanKahlerRicciFlowOptimal2020}, Dervan-Sz\'ekelyhidi proved that the K\"ahler-Ricci flow produces the optimal destabiliser with respect to the \(H\)-functional.

\begin{proposition}
    \label{prop:ricci-potential-smoothing}
    There exists a constant \(C > 0\), depending only on the initial metric \(\omega\), such that for all \(t \ge 0\),
    \[\norm{\rho_{\psi(t + 1)}}_{C^0} \le C\left(\norm{\rho_{\psi(t)}}_{\psi(t)} + H(\psi(t))\right).\]
\end{proposition}

First of all, the evolution equation of the Ricci potential along the K\"ahler-Ricci flow is well known.

\begin{lemma}
    The Ricci potential \(\rho_\psi\) along the K\"ahler-Ricci flow satisfies the evolution equation
    \[\dv{t}\rho_{\psi(t)} = -\Delta_{\psi(t)}\rho_{\psi(t)} + \rho_{\psi(t)} - H(\psi(t)).\]
\end{lemma}

Moreover, under the K\"ahler-Ricci flow, the \(H\)-functional is non-increasing.

\begin{lemma}
    [{\cite{heKahlerRicciSolitonHfunctional2016}}] Under the K\"ahler-Ricci flow, the \(H\)-functional is non-increasing, i.e.
    \[\dv{t}H(\psi(t)) \le 0.\]
\end{lemma}

The final result we will need is the following smoothing estimate, which follows from a log Soblev inequality implied by the monotonicity of Perelman's functional \cite{perelmanEntropyFormulaRicci2002}, see for instance \cite{yeLogarithmicSobolevSobolev2015,zhangUniformSobolevInequality2007}.

\begin{proposition}
    [{\cite[Proposition 9]{mcferonMabuchiMetricKahlerRicci2014}}] 
    \label{prop:smoothing-estimate}
    Let \(f = f(x, t)\) be a nonnegative smooth function on \(X \times [0, \infty)\), such that
    \[\pdv{f}{t} + \Delta_{\psi(t)}f \le 0.\]
    Then there exists a constant \(C > 0\), depending only on the initial metric \(\omega\), such that for all \(t \ge 0\),
    \[\norm{f(\cdot, t + 1)}_{C^0} \le C\norm{f(\cdot, t)}_{L^1(\omega_{\psi(t)})}.\]
\end{proposition}

Once we have this, we are now ready to prove \Cref{prop:ricci-potential-smoothing}.

\begin{proof}
    [Proof of \Cref{prop:ricci-potential-smoothing}]

    Define
    \[\eta(t) = e^t\int_t^\infty e^{-s}H(\psi(s))\dd s.\]
    Since the \(H\)-functional is nonnegative and non-increasing along the K\"ahler-Ricci flow, this is well defined and nonnegative. Moreover, we have that \(0 \le \eta(t) \le H(\psi(t))\) for all \(t\).

    Now set
    \[\zeta(t) = e^{-t}(\rho - \eta).\]
    Then we have that
    \[\pdv{\zeta}{t} = -e^{-t}(\rho - \eta(t)) + e^{-t}\left(-\Delta\rho + \rho - \eta - H + H\right) = -e^{-t}\Delta\rho = -\Delta\zeta.\]

    Define \(f = \zeta^2\). Then
    \[\pdv{f}{t} + \Delta f = 2\zeta\left(\pdv{\zeta}{t} + \Delta\zeta\right) - 2\abs{\nabla\zeta}^2 = -2\abs{\nabla\zeta}^2 \le 0.\]
    Thus, by \Cref{prop:smoothing-estimate}, we have that
    \[\norm{f(\cdot, t + 1)}_{C^0} \le C\norm{f(\cdot, t)}_{L^1(\omega_{\psi(t)})}.\]
    We will now estimate both sides of this inequality. For the left hand side, we may rewrite this as
    \[e^{-2(t+1)}\norm{\rho_{\psi(t + 1)} - \eta(t + 1)}^2_{C^0}.\]
    Similarly, the right hand side can be rewritten as
    \[e^{-2t}\norm{\rho_{\psi(t)} - \eta(t)}^2_{L^2(\omega_{\psi(t)})}.\]
    Thus, up to adjusting constants, we have that
    \[\norm{\rho_{\psi(t + 1)} - \eta(t + 1)}_{C^0} \le C\norm{\rho_{\psi(t)} - \eta(t)}_{\psi(t)}.\]

    But we also have that
    \begin{align*}
        \norm{\rho_{\psi(t + 1)}}_{C^0} &\le \norm{\rho_{\psi(t + 1)} - \eta(t + 1)}_{C^0} + \norm{\eta(t + 1)}_{C^0} \\
        &\le \norm{\rho_{\psi(t + 1)} - \eta(t + 1)}_{C^0} + H(\psi(t + 1)) \\
        &\le \norm{\rho_{\psi(t + 1)} - \eta(t + 1)}_{C^0} + H(\psi(t)),
    \end{align*}
    where we used the fact that \(0 \le \eta(t) \le H(\psi(t))\) for all \(t\), and the fact that the \(H\)-functional is non-increasing along the K\"ahler-Ricci flow.

    Similarly,
    \begin{align*}
        \norm{\rho_{\psi(t)} - \eta(t)}_{\psi(t)} &\le \norm{\rho_{\psi(t)}}_{\psi(t)} + \norm{\eta(t)}_{\psi(t)} \\
        &= \norm{\rho_{\psi(t)}}_{\psi(t)} + V^{1/2}\eta(t) \\
        &\le \norm{\rho_{\psi(t)}}_{\psi(t)} + V^{1/2}H(\psi(t)).
    \end{align*}

    Putting it all together, we thus obtain that
    \[\norm{\rho_{\psi(t + 1)}}_{C^0} \le C\norm{\rho_{\psi(t)}}_{\psi(t)} + (CV^{1/2} + 1)H(\psi(t)).\]
    Taking \(C\) sufficiently large, we obtain the desired estimate.
\end{proof}

It was observed by Donaldson \cite[66]{donaldsonDingFunctionalBerndtsson2017} that along the K\"ahler-Ricci flow,
\[\dv{t}\mcD(\psi(t)) \le -H(\psi(t)).\]
Integrating this from \(0\) to \(t\), we obtain that
\[\int_0^t H(\psi(s))\dd s \le \mcD(\psi(0)) - \mcD(\psi(t)).\]
Thus, as we assume that the Ding functional is bounded from below, we obtain the following result.

\begin{lemma}
    \label{lem:integral-h-functional-bound}
    There exists a constant \(C > 0\), such that
    \[\int_0^\infty H(\psi(s))\dd s \le C.\]
\end{lemma}

Recall our normalisation condition for the Ricci potential, which is that
\[\int_X (e^{\rho} - 1)\omega^n = 0.\]
Thus, we have that
\[H(\psi) = \frac{1}{V}\int_X (\rho_\psi e^{\rho_\psi} - e^{\rho_\psi} + 1)\omega_\psi^n.\]

Set \(h(x) = xe^x - e^x + 1\). Observe that \(h(0) = h'(0) = 0\), \(h''(0) = 1\) and that \(h(x) \ge 0\) for all \(x\), with the only zero being at \(x = 0\).

\begin{lemma}
    There exists a constant \(C > 0\), depending only on \(C_{\text{Per}}\), such that for all \(x\) with \(\abs{x} \le C_{\text{Per}}\), we have that
    \[h(x) \ge Cx^2.\]
\end{lemma}

\begin{proof}
    Set \(g(x) = h(x)/x^2\). Then \(g\) is continuous and positive. Thus, it attains a positive minimum on the closed interval \([-C_{\text{Per}}, C_{\text{Per}}]\).
\end{proof}

Using this, we have that
\begin{equation}
    \label{eq:ricci-potential-l2-bound}
    \begin{split}
        \int_0^\infty \norm{\rho_{\psi(t)}}_{\psi(t)}^2\dd t &= \int_0^\infty \left(\int_X \rho_{\psi(t)}^2\omega_{\psi(t)}^n\right)\dd t \\
        &\le C\int_0^\infty\left(\int_X h(\rho_{\psi(t)})\omega_{\psi(t)}^n\right) \dd t \\
        &\le C\int_0^\infty H(\psi(t))\dd t \\
        &\le C,
    \end{split}
\end{equation}
where the constant \(C\) may change from line to line. We may now prove \Cref{prop:kr-flow-rho-estimate}.

By \cref{eq:ricci-potential-r-bound} and Cauchy-Schwarz, we have that
\begin{align*}
    \int_0^\infty \norm{r(\rho_{\psi(t)})}_{\psi(t)}\dd t &\le C\int_0^\infty\norm{\rho_{\psi(t)}}_{\psi(t)}\norm{\rho_{\psi(t)}}_{C^0}\dd t \\
    &\le C\left(\int_0^\infty\norm{\rho_{\psi(t)}}_{\psi(t)}^2\dd t\right)^{1/2}\left(\int_0^\infty\norm{\rho_{\psi(t)}}_{C^0}^2\dd t\right)^{1/2}.
\end{align*}
The first term is finite, by \cref{eq:ricci-potential-l2-bound}. On the other hand, by \Cref{prop:ricci-potential-smoothing} and Young's inequality, we have that
\[\int_0^\infty\norm{\rho_{\psi(t+1)}}_{C^0}^2\dd t \le C\int_0^\infty\norm{\rho_{\psi(t)}}^2_{\psi(t)}\dd t + C\int_0^\infty H(\psi(t))^2 \dd t.\]
Again, the first term is finite by \cref{eq:ricci-potential-l2-bound}. For the second term, we observe that \(H(\psi(t))\) is non-increasing, and so
\[\int_0^\infty H(\psi(t))^2\dd t \le H(\psi(0))\int_0^\infty H(\psi(t)) \dd t,\]
which is finite by \Cref{lem:integral-h-functional-bound} and Perelman's estimate. This concludes the proof of \Cref{prop:kr-flow-rho-estimate}.

\section{Example: Mukai-Umemura threefold and binary forms}

\label{sec:mukai-Umemura}

Finally to conclude, we will consider the example of the Mukai-Umemura threefold. We will first recall the definition of the Mukai-Umemura threefold, and refer to \cite{donaldsonKahlerGeometryToric2008} for details.

Let \(V_1\) denote the fundamental representation of \(\SL(2, \C)\), and let \(V_6 = \Sym^6(V_1)\), which we observe is the 7-dimensional irreducible representation of \(\SL(2, \C)\). For any \(\Pi \in \Gr_3(\Lambda^2(V_6^*))\), we may define a threefold \(X_\Pi\) by
\[X_\Pi = \{P \in \Gr_3(V_6) \mid \omega\vert_P = 0 \text{ for all }\omega \in \Pi\}.\]
The Mukai-Umemura threefold is the defined as \(X = X_{\Pi_0}\), where \(\Pi_0\) is the three-dimensional subspace of \(\Lambda^2(V_6^*)\) corresponding to the \(\Sym^2(V_1)\) summand in the decomposition
\[\Lambda^2(V_6^*) = V_{10} \oplus V_6 \oplus V_2.\]
In particular, we have that \(\Aut(X) \cong \PSL(2, \C)\), and that \(H^1(X, TX) \cong \Sym^8(\C^2)\) with the usual \(\PSL(2, \C)\)-action.

Let \(V = \Sym^{2d}(\C^2)\), which we may think of as the space of homogeneous polynomial of degree \(2d\) in two variables. Let \(\SL(2, \C)\) act on \(V\), via
\[(g \cdot p)(x, y) = p(g^{-1}(x, y)).\]
As \((-1)^{2d} = 1\), this action descends to an action of \(\PSL(2, \C)\). The stability of points in \(V\) is a classical example in Geometric Invariant Theory, see for example \cite{mumfordGeometricInvariantTheory1994,kirwanCohomologyQuotientsSymplectic1984,nessStratificationNullCone1984,kirwanRefinementsMorseStratification2005}. In particular, we have the following classes of orbits, when we think of \(p\) as a polynomial on \(\P^1\):

\begin{enumerate}[(i)]
    \item the trivial orbit \(\{0\}\),
    \item the orbit of polynomials with all roots with multiplicity less than \(d\), which are closed,
    \item the orbit of polynomials with two distinct roots, each of multiplicity \(d\), which is closed, and each point has stabiliser \(\C^*\),
    \item the orbit of polynomials with a root of multiplicity \(d\) and other roots of multiplicity less than \(d\), which is not closed, and its closure contains the orbit in (iii),
    \item the orbit of polynomials with a root of multiplicity \(m \ge d + 1\), which is not closed, and its closure contains \(0\).
\end{enumerate}

It was shown by Tian \cite{tianKahlerEinsteinMetricsPositive1997} that the deformations corresponding to orbits of type (v) do not admit K\"ahler-Einstein metrics. Thus, this provides a setting where the main result of this paper applies. In \cite{wangKahlerRicciFlowsMukaiUmemura2016}, Wang proved that the K\"ahler-Ricci flow starting from an orbit of type (v) converges to the Mukai-Umemura threefold with its K\"ahler-Einstein metric, up to biholomorphism. We give a complete description of the asymptotics of the K\"ahler-Ricci flow in this case, using our main result.

The action of \(\PSU(2)\) on \(\P^1\) is transitive, and so we may assume without loss of generality that the root of multiplicity \(m \ge d + 1\) is at \([0 : 1]\). Thus, we may write
\[p(x, y) = x^m q(x, y),\]
where \(q\) is a homogeneous polynomial of degree \(2d - m\) in two variables.

\begin{lemma}
    The optimal destabilising one-parameter subgroup for the point \([p] \in \P(V)\) is given by
    \[\lambda(t) = \begin{pmatrix}
        t^{-1} & 0 \\ 0 & t
    \end{pmatrix}.\]
\end{lemma}
The proof of the lemma follows from a direct computation using the Hilbert-Mumford criterion. As \(\PSL(2, \C)\) has rank \(1\), the iterated balancing filtration of \(p\) has only one term, which is given by (a multiple of) \(\lambda(t)\). For any point \([x : y]\) on \(\P^1\), we have that
\[\lim_{t\to 0}\lambda(t) \cdot [x : y] = \lim_{t \to 0}[t^{-1} x : ty] = \begin{cases}
    [1 : 0] & \text{if } x \ne 0, \\
    [0 : 1] & \text{if } x = 0.
\end{cases}\]

In particular, this implies the following result.

\begin{theorem}
    \label{thm:krf-mukai-umemura}
    Let \(Y\) be a small deformation of the Mukai-Umemura threefold \(X\), corresponding to an orbit of type (v). Then there exists \(\xi \in \mathfrak{psu}(2)\), such that the K\"ahler-Ricci flow on \((Y, \omega)\) satisfies
    \[d(\psi(t), F(\exp(i\log(t)\xi))) \le C\]
    for some constant \(C > 0\).
\end{theorem}

In fact, \(\xi\) is given by \(\lambda\), up to conjugation and scaling. Moreover, \(\xi\) corresponds to a test configuration of \(Y\) with central fibre \(X\).

\printbibliography

\end{document}